\documentclass[11pt,a4paper]{article}

\usepackage[margin=1in]{geometry}
\usepackage[T1]{fontenc}
\usepackage[utf8]{inputenc}
\usepackage{lmodern}
\usepackage{microtype}

\usepackage{amsmath,amsfonts,amssymb}
\usepackage{bm}
\usepackage{graphicx}
\usepackage{booktabs,array,tabularx,multirow,makecell}
\usepackage{textcomp}
\usepackage{morefloats}
\usepackage[svgnames,dvipsnames]{xcolor}

\usepackage{authblk}

\usepackage[numbers,square,sort&compress]{natbib}
\usepackage{url}

\usepackage[colorlinks=true,linkcolor=blue,citecolor=blue,urlcolor=blue]{hyperref}

\title{Assured Residual Autonomy for Drone Delivery: Coordinated Evidence on Energy Risk, Runtime Safety, and Solver Regimes}

\author[1]{Kyandoghere Kyamakya}
\author[2]{Taha Benarbia}
\author[1,3]{Selain K.~Kasereka\thanks{Corresponding author. E-mail: \href{mailto:selain.kasereka@aau.at}{selain.kasereka@aau.at}}}

\affil[1]{Transportation Informatics Group, Institute of Smart Systems Technologies, University of Klagenfurt, Universit\"atsstra\ss e 65--67, 9020 Klagenfurt am W\"orthersee, Austria}
\affil[2]{Institute of Maintenance and Industrial Security, Industrial Engineering Department, University of Oran 2 Mohamed Ben Ahmed, 31000 Oran, Algeria}
\affil[3]{Mathematics, Statistics and Computer Science Department, University of Kinshasa, P.O. Box 190, Kinshasa XI, Democratic Republic of the Congo}

\date{}

\begin{document}

\maketitle

\begin{center}
\small E-mail addresses: \href{mailto:kyandoghere.kyamakya@aau.at}{kyandoghere.kyamakya@aau.at} (K.~Kyamakya), \href{mailto:selain.kasereka@aau.at}{selain.kasereka@aau.at} (S.~K.~Kasereka)
\end{center}

\begin{abstract}
Drone delivery couples slow fleet decisions with fast onboard control, so an efficient dispatch plan can still fail because of wind, battery-model error, communication loss, or actuator dynamics. We present Assured Residual Autonomy (ARA), an evidence-governed architecture in which advanced methods may propose actions but do not receive unconditional execution authority. In this paper, ``assured'' is an architectural term: route/resource contracts, stable fallback control, runtime assurance, and an independent final-command filter can limit or reject performance-oriented proposals; it does not mean certification or an unconditional full-aircraft safety guarantee. Earlier experiments show that a compact Cellular Neural Network (CeNN) residual can help in favorable regimes but does not consistently beat strong model-based baselines, and that the original high-order control-barrier-function assurance model fails to transfer to more source-faithful Dryden-wind and actuator dynamics. Three coordinated but separate experiments address the remaining cross-layer gaps. The first models actuator realization explicitly and improves severe stuck-proposal containment while remaining transparent in healthy cases. The second evaluates risk-bounded energy admission on 48,000 untouched missions, reducing admitted-mission reserve violations from 2.11\% to 0.112\%; online adaptation removes the remaining violations in the tested set, although headwind and compound regimes expose conditional-calibration and conservatism limits. The third performs equal-budget fleet optimization and finds no advantage for the tested Simulated-Bifurcation quantum-inspired backend, run on a conventional processor, over strong classical methods. The contribution is therefore an evidence-governed authority architecture in which component authority is strengthened, bounded, reformulated, or removed according to controlled evidence.
\end{abstract}


\section{Introduction}
\label{sec:introduction}
A drone-delivery system must make two kinds of decisions at very different speeds. At the \textbf{fleet level}, it decides which drone serves which request, which route is used, whether a battery reserve is sufficient, and when charging or swapping is needed \cite{b39}. These decisions evolve over seconds or minutes. At the \textbf{vehicle level}, the aircraft must track the route, reject wind, avoid nearby hazards, react to faults, and remain safe every few milliseconds. The two levels cannot be separated completely: a globally efficient route can become unsafe after a gust, battery-model error, obstacle, communication outage, or actuator degradation, while a perfect local controller cannot create energy that was never reserved \cite{b1,b2,b3,b4,b13,b24,b28,b33}.

The paper asks one central question: How should an autonomous delivery stack decide which advanced methods are allowed to influence mission-level decisions and actuator-level commands when models, energy, communication, and disturbances are imperfect? The answer developed here is Assured Residual Autonomy (ARA). ARA treats optimization and learning as proposal generators rather than unquestioned authorities. A proposal may be accepted, attenuated, projected, vetoed, or replaced by fallback logic according to explicit contracts and independent safety checks. The earlier repository label AP-QI-CeNN is retained only for traceability; the revised architecture does not grant privileged status to either the quantum-inspired backend or the CeNN residual.

\textbf{Meaning of ``assured.''} In this manuscript, assured means that performance modules are separated from execution authority and are supervised by explicit resource/safety contracts, fallback logic, runtime checks, and a downstream deterministic filter. It does not mean that the complete drone has been certified, formally verified under all conditions, or validated in flight.

Four rules organize the paper.
\begin{enumerate}
\item \textbf{A representation is not a capability claim.} Quadratic Unconstrained Binary Optimization (QUBO) is a way to encode a binary optimization problem; it is not evidence that a quantum or quantum-inspired solver is faster. Equal-accounting comparison is mandatory \cite{b5,b8,b11,b12,b19,b22,b23,b47,b48,b49,b67,b68,b69,b70,b71}. E3 applies this rule directly.
\item \textbf{A learned controller is not automatically a safety controller.} Learning can improve tracking or adaptation, but its authority must be bounded and removable. Strong classical baselines remain necessary \cite{b10,b21,b28,b35,b81,b88}.
\item \textbf{A safety argument has a domain of validity.} If actuator dynamics, sensing delay, disturbance statistics, or the plant model change, a previously reasonable Control Barrier Function (CBF) or High-Order Control Barrier Function (HOCBF) filter may stop being valid. L/L2 expose this problem; E1 tests a structural repair rather than merely enlarging a disturbance threshold \cite{b78,b85}.
\item \textbf{A component keeps authority only if evidence earns it.} Positive, null, and negative outcomes are all allowed to change the architecture. E2 partially supports energy-risk admission; E3 rejects the tested QI-advantage claim.
\end{enumerate}

The novelty is compositional and methodological, not a claim of first use for the individual ingredients. Energy-risk modeling, drone-delivery routing, residual learning, runtime assurance, actuator-aware barrier ideas, QUBO formulations, and hierarchical planning/control already have substantial prior art \cite{b44,b79,b80,b81,b82,b83,b84,b85,b86,b87,b88,b89}. The narrower contribution is to make authority explicit: proposal modules are replaceable, their permissions are bounded by contracts, and controlled positive, null, or negative evidence is allowed to strengthen, reduce, remove or reformulate their role.

The paper makes four primary contributions.
\begin{enumerate}
\item \textit{Evidence-governed ARA architecture and critical synthesis.} The paper maps energy, routing, QUBO/Ising optimization, digital twins, control, coordination, communication, fault handling, and runtime assurance to eight end-to-end requirements, then organizes them around a simple authority rule: performance modules propose; validators, fallback logic, runtime assurance, and final-command filtering determine what may execute.
\item \textit{Strong-baseline residual-control and failure-to-repair assurance evidence.} The learned CeNN is retained only as a bounded, removable residual; it is explicitly compared with strong classical baselines. The safety chain is allowed to fail: L/L2 expose transfer failure of the scalar-bound HOCBF model, after which E1 changes the model structure by representing command realization explicitly and retests it on untouched/fresh fault seeds.
\item \textit{Three coordinated cross-layer hypothesis tests.} E1 evaluates actuator-aware final-command assurance after transfer failure; E2 directly tests risk-bounded energy admission and online adaptation across 48,000 untouched missions; and E3 compares MILP-HiGHS, GRASP-LS, and CPU Simulated Bifurcation under common end-to-end deadlines, repair, validation, and optimum-reference accounting. These are coordinated but distinct experiments, not one integrated end-to-end flight demonstration.
\item \textit{Reproducibility, negative-result retention, and explicit claim boundaries.} The companion archive preserves protocols, scripts where available, trial-level/final data, statistics, figures, checksums, provenance labels, and claim-to-evidence mappings. Missing historical package-native/HIL/flight assets remain explicitly missing rather than being reconstructed or implied.
\end{enumerate}

\textbf{Scope boundary.} The experimental program supports architecture-level decisions through coordinated evidence, but it does not demonstrate the complete ARA stack running simultaneously in one package-native, impaired-network, HIL, or flight campaign. Whenever the paper says ``cross-layer evidence,'' it means that different contracts are tested with compatible authority logic, not that a complete deployment has already been validated.

Recent work already covers the individual ingredients: energy-risk prediction and delivery-route optimization \cite{b79,b80}; in-flight energy feasibility and rerouting \cite{b83}; residual-dynamics learning \cite{b81}; UAS runtime assurance \cite{b44}; holistic cargo-drone architectures \cite{b82}; adaptive safety barriers \cite{b85}; cross-layer energy-aware planning and control \cite{b86}; QUBO/annealing drone optimization \cite{b87}; and uncertainty-aware residual MPC \cite{b88}. Consequently, broad `first-use' claims are unsafe. The narrower gap is how to govern authority across these layers and how the architecture should change when a module fails a controlled test.

\begin{table}[!htbp]
\caption{Representative positioning against close prior work. Directly demonstrated (Y) and partial/adjacent (P) dimensions are listed using the abbreviations defined below.}
\label{tab:positioning}
\centering
\small
\begin{tabularx}{\columnwidth}{@{}Xp{66pt}p{62pt}@{}}
\toprule
\textbf{Representative study} & \textbf{Direct (Y)} & \textbf{Partial (P)} \\
\midrule
Choudhry et al. \cite{b79} & ER & --- \\
Liu et al. \cite{b80} & DF, ER & FB, XC \\
Kulathunga et al. \cite{b81} & LR & FB, XC \\
Slagel et al. \cite{b44} & ISA & LR \\
Schopferer et al. \cite{b82} & DF, FB, ISA, XC & --- \\
Taye et al. \cite{b83} & DF, ER, FB & ISA, XC \\
Lin et al. \cite{b84} & LR, ISA & --- \\
Guo et al. HERA \cite{b86} & FB, LR, XC & ER, ISA, FZ \\
Tarquini et al. \cite{b87} & DF, SB & ER, FZ \\
Feng et al. \cite{b88} & LR & ISA \\
Johnson et al. RCSR survey \cite{b89} & ISA & DF, ER, FB, LR, XC \\
This revised study (E1--E3 included) & DF, ER, FB, LR, ISA, AA, SB, FZ & XC \\
\bottomrule
\multicolumn{3}{p{\dimexpr\linewidth\relax}}{Table symbols. The Direct and Partial columns list these dimension codes: DF: delivery/fleet planning; ER: uncertainty-aware energy risk/reserve management; FB: in-flight feedback/replanning; LR: learned residual/adaptive control; ISA: independent safety authority downstream of the performance method; AA: explicit actuator realization in the assurance model; SB: solver-regime/QUBO benchmarking; XC: explicit strategic-to-local cross-layer interface/feedback; FZ: coordinated falsification in which negative evidence can demote, remove, or reformulate a component.}\\
\end{tabularx}
\end{table}

As summarized in Table~\ref{tab:positioning}, the evidence codes distinguish between demonstrated and partially addressed dimensions. A Direct designation indicates that the cited study provides evidence in which the corresponding dimension constitutes a central result, whereas Partial denotes adjacent, limited, or incomplete coverage. 

\subsection{How to read the experimental situations}
The historical experiments A-SCG-B-\ldots-L2-QNL answer narrow local-control and assurance questions. The three new experiments then test the main cross-layer gaps that remained. E1 asks whether the assurance model can be structurally repaired after transfer failure. E2 asks whether risk-bounded energy admission actually reduces reserve violations without unacceptable conservatism. E3 asks whether the tested quantum-inspired backend beats strong classical methods when the complete operational deadline is counted. The progression is therefore not ``more AI''; it is ``more demanding evidence about who deserves authority.''

The remainder of the paper reviews the evidence, defines ARA, presents the historical residual-control/assurance chain, reports E1--E3, and then states only the claims that survive the combined program.

\subsection{Abbreviations and notation used throughout the paper}
The paper crosses optimization, control, machine learning, safety, and aerospace engineering. To reduce acronym overload, the most frequently used abbreviations are collected here. Less frequent symbols are also explained immediately after the equation in which they appear.

Table~\ref{tab:abbrev} highlights a fundamental distinction between performance-oriented and assurance-oriented modules. Terms such as CeNN, AE, QUBO, QI, MILP, and MPC refer to methods for generating candidate decisions or control commands. In contrast, RTA, CBF, and HOCBF denote mechanisms that supervise, constrain, validate, or override such proposals when required. The proposed architecture deliberately maintains this separation of roles, ensuring that performance-oriented components do not constitute the final safety authority.

\begin{table*}[!tp]
\caption{Core abbreviations, evidence labels, and solver/control terms used in the manuscript.}
\label{tab:abbrev}
\centering
\footnotesize
\renewcommand{\arraystretch}{0.88}
\begin{tabularx}{\textwidth}{@{}p{0.40\textwidth}X@{}}
\toprule
\textbf{Term} & \textbf{Meaning / role in this paper} \\
\midrule
4-D -- Three spatial dimensions plus time & A route corridor specifies where the drone may be and when. \\
AE -- Autoencoder & A compact neural representation used to encode/denoise features. \\
AE-CeNN -- Autoencoder + Cellular Neural Network & The learned residual path that combines an encoder with a CeNN block. \\
ARA -- Assured Residual Autonomy & Primary name used in this revised manuscript for the evidence-governed cross-layer architecture. \\
AP-QI-CeNN -- Historical repository/trace label & Retained only for continuity with the earlier archive; E3 does not support privileged status for the tested QI backend. \\
CBF -- Control Barrier Function & A mathematical safety constraint used to keep a system inside a permitted set. \\
CeNN -- Cellular Neural Network & A locally coupled nonlinear network used here only for bounded residual correction. \\
CP-SAT -- Constraint Programming -- Satisfiability & A classical discrete-optimization backend that may replace a QUBO solver. \\
CPU / GPU / RAM -- Central Processing Unit / Graphics Processing Unit / Random-Access Memory & Compute and memory resources that matter for deployment. \\
DOI -- Digital Object Identifier & Persistent identifier used to audit literature references. \\
DRL -- Deep Reinforcement Learning & Learning by interaction using deep neural models. \\
DT -- Digital Twin & A continuously updated predictive model/state service, not merely a dashboard. \\
GNSS -- Global Navigation Satellite System & Satellite-based positioning, whose degradation is a relevant disturbance. \\
HIL / SIL -- Hardware-in-the-Loop / Software-in-the-Loop & Validation stages before flight testing. \\
HOCBF -- High-Order Control Barrier Function & A CBF construction for constraints whose input appears after more than one derivative. \\
KPI -- Key Performance Indicator & A metric used to judge routing, control, safety, or deployability. \\
LMPC / MPC -- Linear Model Predictive Control / Model Predictive Control & Model-based controllers that optimize future behavior subject to constraints. \\
LQR -- Linear-Quadratic Regulator & A strong classical feedback-controller baseline. \\
MILP -- Mixed-Integer Linear Programming & A classical optimization backend for discrete/continuous planning problems. \\
OOD -- Out-of-Distribution & A condition unlike the data used to build or calibrate a learned model. \\
OSQP -- Operator Splitting Quadratic Program solver & The solver used for the constrained LMPC comparator in the SCG-derived subset. \\
QAOA -- Quantum Approximate Optimization Algorithm & A gate-based quantum optimization method discussed in the review. \\
QI -- Quantum-Inspired & Classical methods inspired by quantum/Ising optimization ideas. \\
QNL -- Structured Quadratic Nonlinearity ablation & The experiment testing explicit XX/XY second-order CeNN terms. \\
QUBO -- Quadratic Unconstrained Binary Optimization & A binary problem representation; it is not itself a solver. \\
RMSE -- Root-Mean-Square Error & Average tracking-error magnitude with larger errors weighted more strongly. \\
RQ -- Research Question & The experimental question being tested. \\
RTA -- Runtime Assurance & Independent logic that can limit, reject, or replace an advanced controller at runtime. \\
SoC / SoH -- State of Charge / State of Health & Remaining battery charge / longer-term battery condition. \\
UAV / UAS -- Unmanned Aerial Vehicle / Unmanned Aircraft System & The drone / the drone plus the broader operational system. \\
CI -- Confidence Interval & An uncertainty interval for an estimated quantity; paired 95\% CIs are used where appropriate. \\
CVaR -- Conditional Value-at-Risk & A tail-risk measure discussed in energy-risk prior work. \\
E1 / E2 / E3 -- New cross-layer experiments & E1: actuator-aware assurance; E2: energy-risk admission/adaptation; E3: equal-budget solver benchmark. \\
GRASP-LS -- Greedy Randomized Adaptive Search Procedure + Local Search & The strong anytime classical heuristic used in E3. \\
H1--H4 -- Original falsifiable hypotheses & Energy risk, solver regime, bounded residual adaptation, and compositional assurance. \\
SB-QI -- Simulated-Bifurcation quantum-inspired backend & The CPU QUBO/Ising backend tested in E3; E3 does not support privileged status for this tested backend. \\
\bottomrule
\end{tabularx}
\end{table*}

\subsection{Core concepts used throughout the paper}
\textbf{Proposal.} A candidate plan or command produced by an optimizer, controller, or learned module. A proposal is not automatically executable.

\textbf{Authority.} Permission to influence the mission or the actuator command. Authority can be full, attenuated, conditional, or zero.

\textbf{Contract.} A machine-checkable set of conditions that must remain true, such as energy reserve, timing, airspace, separation, command margin, or model-validity requirements.

\textbf{Assurance.} Independent logic that checks or constrains a proposal before execution. In ARA this role is intentionally separated from the module trying to improve performance.

\textbf{Guarantee.} A statement that is valid only under clearly stated assumptions. The HOCBF statements in this paper are conditional on their surrogate model, bounds, feasibility, timing, and command-realization assumptions; the complete aircraft is not claimed to have an unconditional formal guarantee.

\textbf{Evidence level.} The provenance and strength of an experiment. Synthetic, benchmark-derived, source-derived, pinned-source, package-native, HIL, and flight evidence are not treated as interchangeable.

\textbf{One-sentence reading rule.} The planner or learner may suggest what to do; the resource and safety layers decide whether that suggestion is allowed to become an executed action.

\section{Problem Definition and Eight End-to-End Requirements}
\label{sec:problem}

\subsection{A complete solution must connect planning, control, energy, and safety}
The delivery-system state includes customer requests, drone positions and health, payload, state of charge (SoC), state of health (SoH), charging availability, predicted wind and weather, airspace constraints, communication quality, mission priorities, and confidence in the models used to predict future feasibility. The planner chooses assignments and route sequences, but the feasibility of those choices depends on vehicle physics and future disturbances. Energy cannot be reduced to Euclidean distance because payload, headwind, vertical motion, hover, takeoff, landing, and battery condition change consumption \cite{b2,b3,b13,b18,b24,b25,b55,b60}.

To avoid reporting propulsion savings while ignoring computational overhead, total mission energy should be decomposed as
\begin{equation}
E_{tot} = E_{prop} + E_{compute} + E_{comm} + E_{aux}.
\label{eq:etot}
\end{equation}

\textbf{Symbols.} $E_{tot}$: total mission energy; $E_{prop}$: propulsion energy; $E_{compute}$: onboard computation energy; $E_{comm}$: communication energy; $E_{aux}$: energy used by auxiliary electronics.

Here, $E_{prop}$ is propulsion energy, $E_{compute}$ onboard computation energy, $E_{comm}$ communication energy, and $E_{aux}$ auxiliary electronics energy. The decomposition becomes important when accelerator-heavy inference, high-rate perception, or frequent cloud communication is introduced \cite{b5,b7,b21,b29}.

A complete autonomous delivery system must connect global planning with fast onboard control while continuously accounting for energy, environment, mission constraints, uncertainty, communication, and independent safety assurance. This motivates a contract-based rather than a monolithic architecture.

\subsection{Eight mandatory requirements}
The review consolidates eight recurring requirements. A method that cannot address one or more of them can still be scientifically valuable, but it should be described as a partial solution rather than an end-to-end autonomous-delivery architecture.

\begin{table*}[!tp]
\caption{Eight end-to-end requirements for a credible drone-delivery autonomy stack.}
\label{tab:requirements}
\centering
\small
\begin{tabularx}{\textwidth}{@{}p{0.27\textwidth}X@{}}
\toprule
\textbf{Requirement} & \textbf{Acceptance test} \\
\midrule
R1 -- Credible energy feasibility & Payload/wind/flight-phase energy, SoC/SoH, reserve, charging/swapping are modeled and checked \cite{b2,b3,b13,b24,b25,b55,b60}. \\
R2 -- Fleet-scale optimization & Useful solution quality is obtained before the operational deadline as fleet/customer size grows \cite{b4,b8,b9,b11,b12,b22,b23,b29,b30}. \\
R3 -- Real-time onboard control & Bounded cycle time, tracking accuracy, disturbance rejection, and stable fallback are demonstrated \cite{b10,b21,b28,b35}. \\
R4 -- Dynamic adaptation & Rolling/event-triggered recourse handles demand, wind, obstacle, energy, and model changes without excessive churn \cite{b15,b16,b24,b25,b26,b51}. \\
R5 -- Safe multi-drone coordination & Deconfliction remains meaningful under latency, loss, handover, or cloud outage \cite{b4,b6,b14,b17,b37,b46,b52}. \\
R6 -- Compute/power feasibility & Memory, latency, electrical power, thermal load, and graceful overload are measured \cite{b5,b10,b21,b29}. \\
R7 -- Safety/fault/security/airspace assurance & Hard geofence, reserve, separation, actuator and degraded-mode constraints are independently enforced \cite{b28,b30,b32,b33,b38,b40,b41,b42,b43,b44,b72}. \\
R8 -- Deployability/verifiability & Interfaces, baselines, SIL/HIL/flight evidence, regression tests, and reproducibility artifacts are explicit \cite{b13,b21,b22,b23,b30,b34,b35,b38}. \\
\bottomrule
\end{tabularx}
\end{table*}

Table~\ref{tab:requirements} should be interpreted as a completeness-oriented assessment rather than as a collection of independent sufficient conditions. No single row is sufficient to characterize the coverage of the overall autonomous delivery problem. For example, a routing-oriented study may address R1--R2 while providing limited coverage of R3 or R7, whereas a controller-oriented study may address R3 without establishing fleet-level feasibility. The table therefore serves both as a completeness checklist and as a safeguard against interpreting a strong result for an individual component as evidence of an end-to-end solution. These requirements are applied at two stages of the analysis: first, to structure and assess the related literature, and subsequently, to distinguish architectural coverage from the maturity of the supporting experimental evidence.

\section{Review Method, Critical State of the Art, and Novelty Boundary}
\label{sec:review}

\subsection{Review basis, inclusion logic, and evidence lens}
The review is a structured critical engineering synthesis \cite{b75} rather than a statistical meta-analysis. It asks whether each cited method helps satisfy one or more of the eight requirements and, equally important, what it \textbf{does not} demonstrate. The emphasis is on primary or technically detailed sources with persistent identifiers, explicit models/experiments, and enough information to separate component success from end-to-end autonomy. The review is used to define claim boundaries, not to manufacture a ``first ever'' statement.

\subsection{Reproducible search and reference verification}
The earlier review was DOI-audited. The revised novelty audit adds close 2021--2026 work identified by title, DOI, IEEE Xplore/NASA/official proceedings metadata, or stable publisher pages. New references were checked for title, authors, venue/year, and DOI or persistent proceedings identifier before inclusion. This matters because the closest 2025--2026 papers materially narrow what can safely be claimed as novel.

\subsection{High-level anchor literature}
General drone-delivery surveys establish the routing/logistics context \cite{b1,b59,b61,b62,b63}. UAV-network surveys show that communication, localization, edge/cloud resources, and security interact in multi-UAV systems \cite{b64,b65}. Digital-twin reviews emphasize synchronization, model fidelity, consistency, and uncertainty \cite{b45,b66}. Safety and system-of-systems sources emphasize explicit envelopes, fallback, verification, and integration evidence \cite{b32,b40,b41,b42,b43,b44,b53,b54,b58}. The 2026 RCSR survey likewise argues that uncertainty, certifiable safety, and resource awareness are often fragmented rather than jointly validated \cite{b89}.

\subsection{Energy-aware routing and physical mission feasibility}
Energy-aware drone planning is not new. Load/wind-aware and realistic delivery models already show that Euclidean distance is an inadequate feasibility proxy \cite{b2,b3,b13,b18,b50,b60}. Choudhry et al. use a deep energy model trained on real flights and CVaR to quantify preflight battery-depletion risk \cite{b79}. Liu et al. go closer to delivery operations by combining a Mixture Density Network energy distribution with an energy-risk criterion and stochastic route optimization for a drone fleet \cite{b80}. Taye et al. move the question into flight: measured battery/energy state is monitored in real time and an infeasible mission can be rerouted to an emergency landing site \cite{b83}. Battery-reliability work further shows that SoC alone is insufficient because aging, faults, thermal behavior, and BMS uncertainty influence mission safety \cite{b55}.

These sources mean that E2 must \textbf{not} be described as the first uncertainty-aware energy planner, the first energy-risk gate, or the first in-flight energy-feasibility monitor. E2 contributes something narrower: the manuscript's specific resource-admission contract is subjected to a large, preregistered calibration/test campaign that reports reserve violations, unsafe admission, false rejection, conditional coverage failure, and online adaptation using the same mission population.

\subsection{Dynamic, stochastic, and robust recourse}
Dynamic routing increasingly treats demand, travel conditions, energy, and failures as time varying \cite{b24,b25,b26,b51}. The unresolved systems question is not whether replanning exists; it is \textbf{when} a disturbance should be absorbed by local feedback, repaired at the edge, or trigger strategic replanning, while preserving the same mission invariants. Liu et al. explicitly leave dynamic-event response as an extension of their energy-aware route-planning framework \cite{b80}, while Taye et al. demonstrate mission-level energy contingency management for a single aircraft \cite{b83}. ARA therefore uses a hierarchy: small deviations stay local, medium deviations can trigger route repair, and persistent resource-contract violations can force diversion/reassignment.

\subsection{Quantum, Ising, QUBO, and quantum-inspired optimization}
QUBO and Ising formulations are mature representations, and multiple drone/vehicle-routing studies already use quantum or quantum-inspired backends \cite{b5,b8,b11,b12,b19,b22,b23,b31}. Benchmarking literature repeatedly warns that apparent advantage depends on instance structure, embedding, preprocessing, hardware, and time accounting \cite{b47,b48,b49,b67,b68,b69,b70,b71}. Tarquini et al. are especially close to E3: they formulate the drone-delivery packing problem as QUBO and compare quantum annealing, simulated annealing, and classical global-optimization tools \cite{b87}.

Consequently, the revised paper does not claim novelty from ``using QUBO for drone delivery'' and does not infer merit from the QI label. E3 asks a stricter engineering question: when common preprocessing, decoding/repair, validation, and operational deadline are counted, does the tested CPU Simulated-Bifurcation backend actually beat a strong classical heuristic? The answer is no. This negative result is used to \textbf{reduce} architectural privilege rather than to defend the original branding.

\subsection{Digital twins from monitoring to predictive decision support}
Digital twins in aviation span condition/fleet monitoring \cite{b45}, airspace/trajectory representations \cite{b46,b73}, autonomous-drone design \cite{b56}, propulsion component twins \cite{b57}, and broader consistency/synchronization questions \cite{b66}. In this paper a digital twin is used narrowly as a continuously calibrated predictive state/model service with quantified uncertainty. A screen or simulator is not enough. The important output is a decision quantity with an uncertainty statement that can be checked against a resource/safety contract. E2 operationalizes this idea at the mission-energy level, but its scenario-level calibration failures also show why a ``digital twin'' label alone is not evidence of trustworthy prediction.

\subsection{Onboard robust control and learned residual dynamics}
Robust and MPC methods provide strong references for constrained tracking and fault/disturbance handling \cite{b28,b35}. Neural direct-control and reinforcement-learning methods can adapt rapidly \cite{b10,b14,b15,b16,b21,b27}. Residual-learning approaches already exist: Kulathunga et al. learn residual dynamics between a high-level model and multirotor tracking system, including real-world flight evaluation \cite{b81}. More recently, Feng et al. learn both residual mean and covariance and propagate uncertainty through chance-constrained MPC for aggressive quadrotor tracking \cite{b88}.

Therefore the CeNN itself is not the paper's main novelty. It is one compact residual instance used to study a more general authority question. The relevant test is whether a bounded learned correction helps \textbf{without replacing the stable baseline or owning the safety decision}. The SCG result, where constrained MPC is substantially better, is deliberately retained because it prevents an unsupported ``learned controller superiority'' narrative.

\subsection{Multi-UAV coordination, communication, and operational architectures}
Fleet operation cannot assume perfect low-latency communication or unlimited airspace \cite{b4,b6,b17,b20,b37,b46,b52,b64,b65}. Schopferer et al. present a particularly important holistic autonomous cargo-drone architecture that integrates onboard mission/contingency management, trajectory planning, robust flight control, safe landing, communication management, and runtime monitoring \cite{b82}. This is a strong warning against claiming that ARA is the first holistic cargo-drone architecture. ARA's distinction is instead its explicit evidence/authority logic and its coordination of strategic energy/solver tests with local learned-control and independent-safety tests.

\subsection{Runtime assurance, barrier safety, and actuator dynamics}
Control Barrier Functions (CBFs) provide a mechanism for keeping state inside an admissible set \cite{b40}, while Simplex/RTA architectures separate an advanced controller from trusted fallback and switching logic \cite{b41,b42,b43,b44,b54}. Slagel et al. apply formal verification ideas directly to autonomous UAS RTA \cite{b44}. Lin et al. combine Gaussian-process disturbance estimation with adaptive barrier functions for quadrotor safety \cite{b84}. Huang and Chen show in another vehicle domain that high-level barrier safety can become invalid if low-level actuator dynamics are assumed to execute commands ideally; they integrate actuator dynamics directly into the barrier framework and validate it in HIL \cite{b85}.

This prior art means E1 must not be sold as the first actuator-aware barrier concept. Its scientific value is the \textbf{sequence}: the manuscript first exposes its own transfer failure, diagnoses command-realization error as part of the failure mechanism, changes the model structure, freezes calibration, and then tests the revised mechanism on untouched/fresh fault seeds.

\subsection{Recent cross-layer competitors: HERA and risk-calibrated planning}
The closest recent novelty threat is Guo, Peng, and He's 2026 IEEE Access HERA architecture \cite{b86}. HERA couples global risk-aware energy planning with learning-based robust tube MPC and online safety-margin adaptation in complex urban wind fields. It is therefore unsafe for this paper to claim the first cross-layer energy-aware UAV architecture, the first integration of energy planning and robust local control, or the first use of an energy-risk contract. The RCSR survey \cite{b89} likewise shows that risk calibration, certifiable safety, and resource awareness are becoming an explicit research direction.

ARA remains different in emphasis. HERA asks how to plan/control one UAV through challenging wind while accounting for robust cost. This paper asks which strategic and local methods deserve authority after controlled substitution and falsification. It adds an equal-budget fleet-solver rejection result, a reserve-admission calibration/conservatism study, a residual-controller strong-baseline loss, and an assurance transfer-failure/reformulation chain under one claim-evidence framework.

\subsection{What is and is not claimed as novel}
The focused novelty audit yields a conservative boundary. The following are \textbf{not} safe standalone novelty claims: a new energy-risk planner; a new residual-learning concept; a new CBF/RTA concept; the first actuator-aware safety idea; the first QUBO representation for drone delivery; or the first planner-controller cross-layer UAV architecture.

The novelty that survives is the combination of: (i) \textbf{replaceable proposal modules with explicit authority contracts}, (ii) a \textbf{common evidence architecture} spanning energy admission, fleet solver choice, residual control, and final-command assurance, (iii) \textbf{falsification that changes architectural status} rather than being relegated to a limitations paragraph, and (iv) the failure-to-repair sequence in which a safety model is reformulated after transfer failure and independently retested.

\section{Reference Architecture: Performance Modules Are Replaceable; Independent Assurance Authority Is Not Optional}
\label{sec:architecture}

\subsection{Design principle}
ARA is built around a strict separation of authority. The predictive planner may propose efficient fleet actions, and the residual CeNN may propose fast local corrections, but neither is the final execution authority. A route/resource validator can reject strategic proposals, a stable nominal controller remains available if learning disappears, hard runtime-assurance checks can veto or attenuate learned authority, and a downstream deterministic filter constrains the final command. The word ``assured'' therefore refers to this separation and supervision architecture, not to certification \cite{b32,b40,b41,b42,b43,b44,b54}.

\begin{figure}[!htbp]
\centering
\includegraphics[width=\columnwidth,height=0.42\textheight,keepaspectratio]{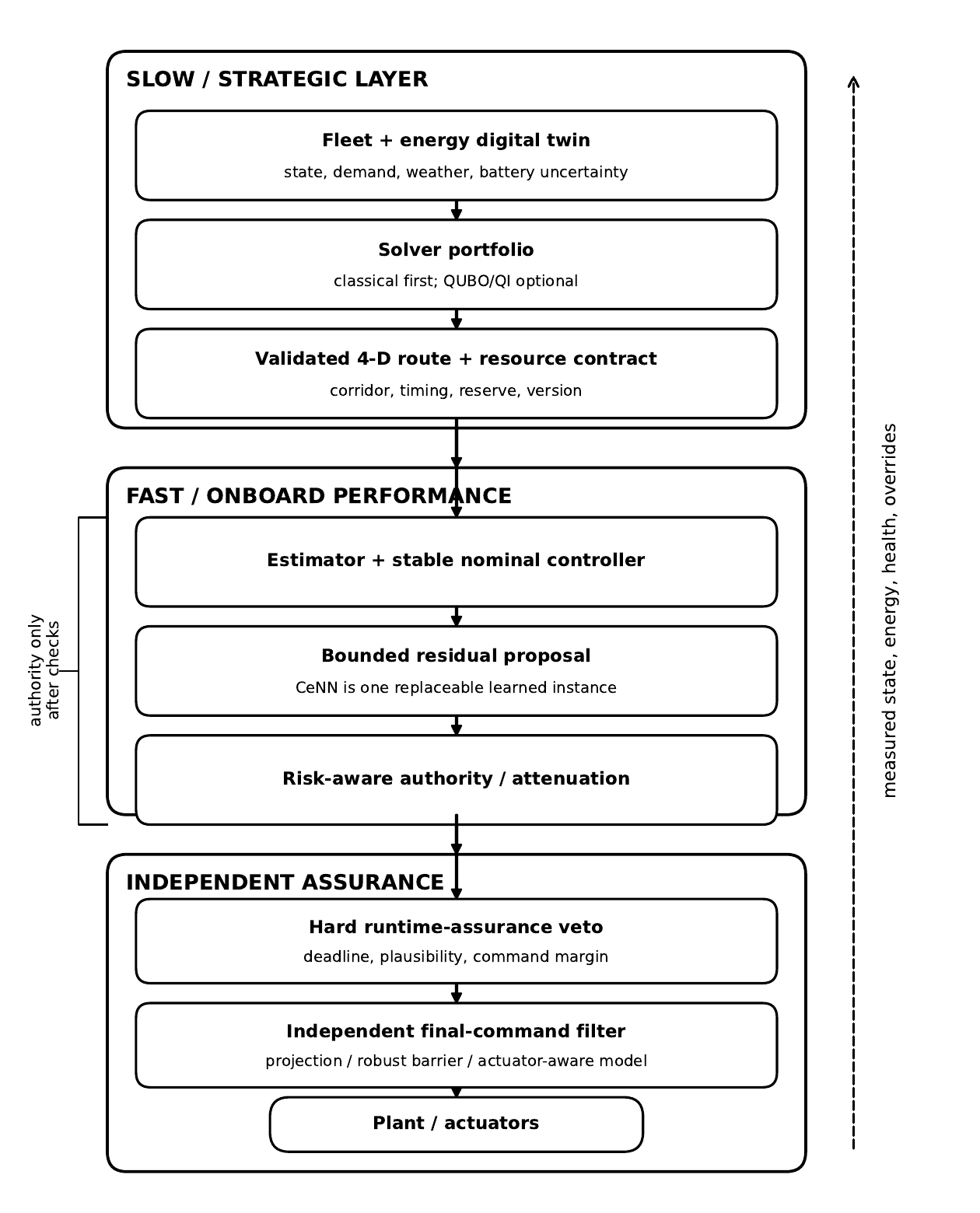}
\caption{Assured Residual Autonomy (ARA) authority chain. Performance modules produce proposals; contracts, runtime vetoes, and an independent final-command layer retain execution authority. ``Assured'' is architectural and does not denote certification.}
\label{fig:ara}
\end{figure}

As Figure~\ref{fig:ara} illustrates, the architecture should be read from top to bottom, following the direction of authority rather than the direction of computation. Slow fleet- and energy-level planning yields a route contract, which the onboard chain then executes under a stable nominal controller, with bounded learned corrections layered beneath it. The key point Figure~\ref{fig:ara} conveys is that no learned component ever owns the actuator directly: risk weighting, hard runtime assurance (RTA), and an independent deterministic filter each stand between the learning layer and final execution.

The architecture can be understood as two decision timescales plus an independent assurance chain. The fleet brain handles comparatively slow assignment, energy-aware routing, scheduling, charging, and deconfliction. The onboard brain performs estimation, trajectory tracking, bounded adaptive correction, and local avoidance. The assurance chain can reject or constrain both strategic and local proposals. Measured energy, tracking, communication status, vehicle health, overrides, and timing are returned to the predictive layers so subsequent decisions reflect actual rather than nominal conditions.

\subsection{Fourteen replaceable functional layers}
\begin{figure*}[!tp]
\centering
\includegraphics[width=0.95\textwidth]{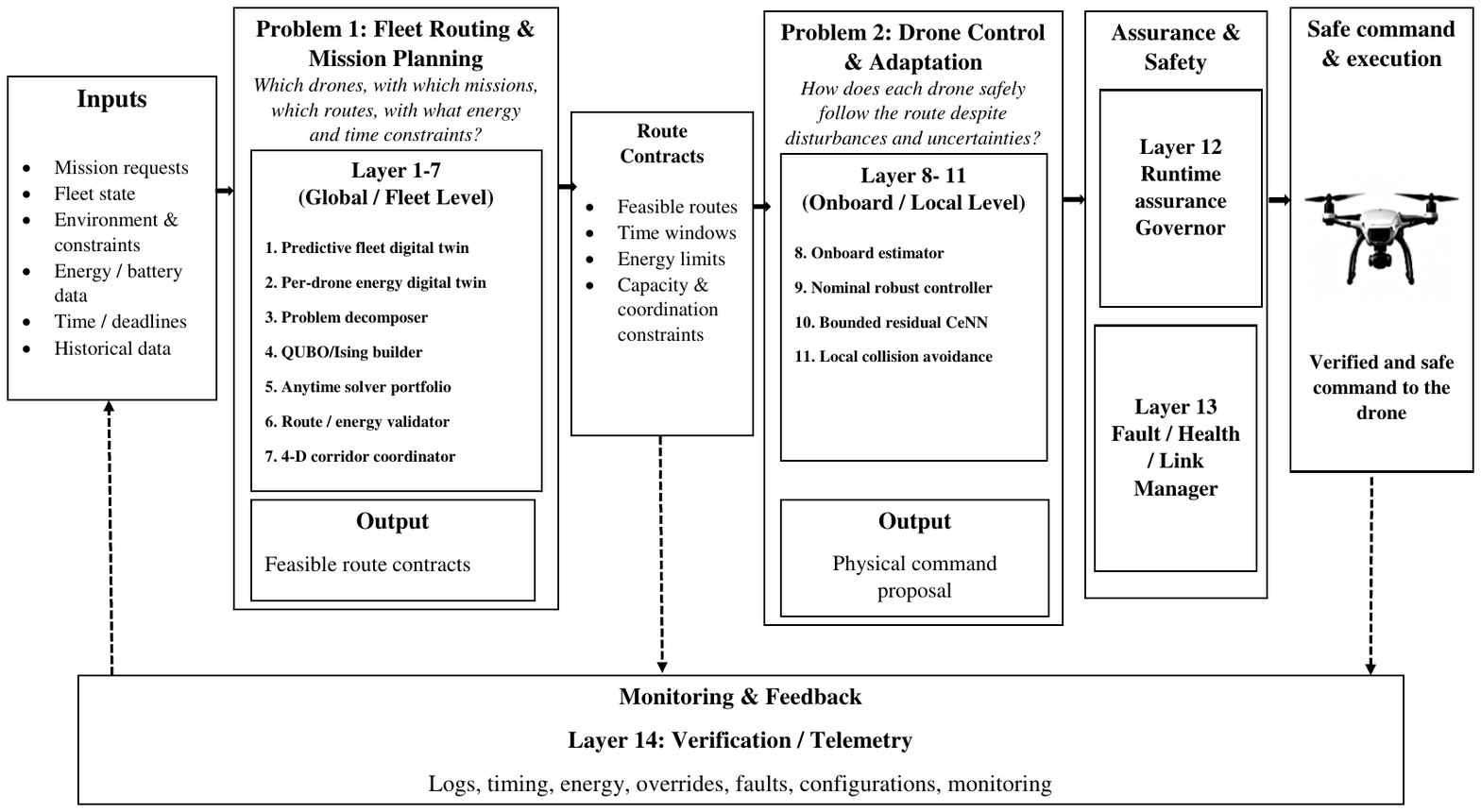}
\caption{Multi-layer architecture of the proposed ARA framework for drone delivery.}
\label{fig:layers}
\end{figure*}

The fourteen ARA layers can be viewed as three interconnected functional groups corresponding to the main stages of the autonomous delivery process. Layers 1--7 primarily address the fleet-level routing and mission-planning problem: they integrate fleet, energy, mission, and environmental information, decompose the planning problem, generate candidate solutions, and validate them before producing a feasible route and resource contract. This contract provides the main interface with the onboard autonomy group (Layers 8--11), where the drone estimates its local state, applies the nominal robust controller, generates bounded residual corrections, and performs local collision avoidance while respecting the constraints received from the fleet level. The resulting control proposal is then passed to the assurance and evidence group (Layers 12--14), which provides runtime assurance, fault/health/link management, and verification/telemetry. These groups are not independent processing blocks: the route contract and associated constraints flow from the fleet level to the onboard level, while state, energy, fault, and execution information are fed back to support replanning and assurance. The runtime assurance layer retains independent authority to accept, modify, or reject proposed actions and to invoke a safe fallback when required. Figure~\ref{fig:layers} summarizes this problem-to-layer mapping and highlights the interfaces connecting fleet-level planning, onboard control, and cross-layer assurance.

\begin{table}[!htbp]
\caption{Fourteen functional layers of the ARA reference architecture.}
\label{tab:layers}
\centering
\small
\begin{tabularx}{\columnwidth}{@{}p{90pt}X@{}}
\toprule
\textbf{Layer} & \textbf{Core function} \\
\midrule
1. Predictive fleet digital twin & Demand, weather, airspace, charging, links, health. \\
2. Per-drone energy digital twin & SoC/SoH, payload/wind/flight-phase energy, uncertainty. \\
3. Problem decomposer & Zones, time windows, task allocation, arc pruning. \\
4. QUBO/Ising builder & Solver-neutral discrete formulation. \\
5. Anytime solver portfolio & Classical/QI/quantum backend under a fixed deadline. \\
6. Route/energy validator & Hard path, reserve, time, risk checks. \\
7. 4-D corridor coordinator & x-y-z-time reservations and conflict repair. \\
8. Onboard estimator & State, wind/model mismatch, confidence. \\
9. Nominal robust controller & Stable baseline independent of CeNN/cloud. \\
10. Bounded residual CeNN & Small adaptive correction under resource/authority contracts. \\
11. Local collision avoidance & Sensing-based separation during link loss. \\
12. Runtime assurance governor & Reject/attenuate/project unsafe learned proposals. \\
13. Fault/health/link manager & Normal/\allowbreak degraded/\allowbreak disconnected/\allowbreak emergency modes. \\
14. Verification/telemetry & Versioned logs, timing, energy, overrides, faults, configs. \\
\bottomrule
\end{tabularx}
\end{table}

As summarized in Table~\ref{tab:layers}, the architecture is governed by a replaceability principle. Performance-oriented components, including optimizers, digital-twin models, and learned residuals, may be modified or replaced, whereas route-contract semantics, hard validation, fallback mechanisms, and final safety authority remain stable. This separation supports interpretable component level experimentation while preventing any individual advanced module from becoming a single point of failure. Replaceability is central rather than incidental. The QUBO backend may be replaced by MILP, CP-SAT, large-neighborhood search, or another solver; the energy predictor may be physics-based, learned, or hybrid; and the CeNN can be replaced by another bounded residual. Such substitutions should not change route-contract semantics, hard safety checks, or fallback authority. This enables controlled experiments in which one component changes while the rest of the architecture remains fixed.

\section{Cross-Layer Contracts: Energy, Planning, and 4-D Route Agreements}
\label{sec:contracts}

\subsection{Per-drone energy digital twin and risk-bounded admission}
The energy model is not a soft objective attached to geometric distance. It is motivated by evidence that payload, wind, battery condition, propulsion dynamics, and flight phase materially change feasibility \cite{b2,b13,b51,b55,b57,b60}. Let predicted mission energy have mean $\mu_{E}$ and uncertainty $\sigma_{E}$. A conservative estimate is
\begin{equation}
E_{risk} = \mu_{E} + \kappa\sigma_{E},
\label{eq:erisk}
\end{equation}

\textbf{Symbols.} $E_{risk}$: conservative energy estimate used for admission; $\mu_{E}$: mean predicted mission energy; $\sigma_{E}$: uncertainty of that prediction; $\kappa$: safety multiplier chosen for the desired coverage/risk level.

\noindent where $\kappa$ is selected from a desired risk/coverage level. Mission admission requires
\begin{equation}
E_{risk} + E_{reserve} \leq E_{available}.
\label{eq:admission}
\end{equation}

\textbf{Symbols.} $E_{risk}$: risk-adjusted predicted mission energy from (\ref{eq:erisk}); $E_{reserve}$: mandatory energy reserve; $E_{available}$: usable energy currently available on the vehicle.

The reserve is a hard invariant. The optimizer is not allowed to pay a finite penalty to violate it. During flight, measured power and remaining energy update the twin; persistent mismatch can trigger speed adjustment, route repair, reassignment, charging, swapping, diversion, or safe return \cite{b24,b25}. A credible twin must therefore be calibrated across payload, wind direction/magnitude, temperature, battery aging, and flight phase, and must report bound coverage rather than only mean error. \textbf{E2 later tests this exact contract directly.} Its pooled result is strong, but the headwind and compound cases show why calibration must also be checked conditionally rather than only in aggregate.

\subsection{QUBO as an interface rather than an algorithm}
A generic binary fleet-planning problem can be represented as
\begin{equation}
\min_{z \in \{0,1\}^{n}} z^{T}Qz,
\label{eq:qubo}
\end{equation}

\textbf{Symbols.} $z$: binary decision vector; $n$: number of binary decisions; $Q$: matrix containing objective and penalty coefficients; $z^{T}Qz$: objective value of the encoded binary problem.

\noindent where $z$ encodes assignments/arcs/time decisions and $Q$ combines objective and penalty terms. The architecture does not infer solver merit from this representation. Exact, heuristic, simulated-bifurcation, quantum-inspired, annealing, or gate-based backends are all admissible if they share identical preprocessing, feasibility checks, time limits, and reported accounting \cite{b47,b67,b69,b70,b71}.

The planner should be hierarchical and anytime: physically impossible arcs are removed before encoding; a decomposer restricts the neighborhood; warm starts preserve feasible incumbents; and the system retains the best validated feasible plan at the operational deadline. A solver that misses its deadline loses authority rather than delaying safety-critical execution. \textbf{E3 later applies this rule under common end-to-end deadlines.} The tested SB-QI backend does not outperform strong classical baselines, so QUBO remains a solver-neutral interface and the QI backend loses privileged status in the revised architecture.

\subsection{Validated 4-D route contracts}
The strategic planner should not send a geometric polyline to the aircraft. It should send a route contract containing space-time corridor, reserve, timing, speed/altitude envelope, expiry, and version information. One abstract contract is
\begin{equation}
\mathcal{C}_{i} = \left( \Gamma_{i}(t),\, [t_{s},t_{e}],\, E_{reserve},\, \mathcal{A}_{i},\, \nu_{i} \right),
\label{eq:contract}
\end{equation}

\textbf{Symbols.} $\mathcal{C}_{i}$: contract for drone $i$; $\Gamma_{i}(t)$: permitted 4-D space-time corridor; $[t_{s},t_{e}]$: valid start/end time window; $E_{\mathrm{reserve}}$: required energy reserve; $\mathcal{A}_{i}$: operational constraints such as airspace/speed/altitude rules; $\nu_{i}$: version or freshness identifier.

A contract is accepted only after energy, airspace, timing, and separation checks pass. Strategic deconfliction is then separated from local sensing-based avoidance: loss of the fleet link does not remove local collision avoidance or safe-return logic.

Event handling follows a hierarchy. Small disturbances should be absorbed by local feedback; medium deviations can trigger edge-level route repair; large or persistent changes trigger fleet replanning. Hysteresis and minimum dwell times prevent oscillation between levels. This architecture preserves common invariants while allowing different recourse time scales.

\section{Bounded CeNN Residuals, Independent Assurance, and Testable Hypotheses}
\label{sec:cenn}

\subsection{Why residual rather than end-to-end learned control}
The nominal controller remains responsible for baseline stabilization and tracking. Learning is used only to supply a bounded correction:
\begin{equation}
u_{prop} = u_{nom} + \Delta u_{learned},\qquad \| \Delta u_{learned} \| \leq r_{\max}.
\label{eq:residual}
\end{equation}

\textbf{Symbols.} $u_{prop}$: command proposed before the final assurance layer; $u_{nom}$: stable nominal-controller command; $\Delta u_{learned}$: learned correction; $r_{\max}$: hard maximum size of that learned correction; $\|\cdot\|$: vector norm.

If the learned update is late, invalid, low-confidence, or explicitly disabled, the residual is set to zero and the nominal controller continues. This converts the learned block from a single point of failure into a performance option.

A continuous-time Chua-Yang-style CeNN cell \cite{b36} can be represented as
\begin{equation}
\dot{x}_{c} = - x_{c} + \sum_{d \in \mathcal{N}_{c}} A_{cd}y_{d} + \sum_{d \in \mathcal{N}_{c}} B_{cd}\xi_{d} + b_{c},
\label{eq:cenn}
\end{equation}

\textbf{Symbols.} $x_{c}$: internal state of cell $c$; $\dot{x}_{c}$: time derivative of that state; $\mathcal{N}_{c}$: neighbors connected to cell $c$; $A_{cd}$: feedback coupling from neighbor output $y_d$; $B_{cd}$: coupling from input $\xi_{d}$; $b_{c}$: bias; $y_{d}$: bounded nonlinear output of cell $d$.

\noindent with bounded nonlinear output $y_{c} = f(x_{c})$. In the current experimental implementation, the baseline uses $Y = \tanh(X)$ in its internal relaxation, so the retained CeNN is already nonlinear even without explicit quadratic state products. The practical question is therefore not whether CeNNs are nonlinear, but whether their topology and bounded residual improve closed-loop behavior within resource and authority budgets.

\subsection{Protected temporal residual and exact fallback}
The experiments ultimately retain a strong current-only path and isolate temporal information in a separate side branch:
\begin{equation}
r = r_{current} + s\,\Delta r_{history},\qquad 0 \leq s \leq 1.
\label{eq:branch}
\end{equation}

\textbf{Symbols.} $r$: total residual command; $r_{current}$: frozen current-state residual; $\Delta r_{history}$: additional history-based correction; $s$: authority/gate on the history branch, restricted to $0 \leq s \leq 1$.

The key architectural property is exact fallback: $s = 0$ returns the frozen current-only controller. This is safer and easier to audit than direct history concatenation, because historical features cannot corrupt the base representation when the side branch is disabled.

\subsection{Independent runtime assurance and final-command filtering}
Safety-critical conditions are not ordinary weighted preferences. Let
\begin{equation}
\mathcal{C} = \{ x : h_{k}(x) \geq 0,\ k = 1,\ldots,K \}
\label{eq:safeset}
\end{equation}

\textbf{Symbols.} $\mathcal{C}$: set of states treated as safe/admissible; $x$: current system state; $h_{k}(x)$: $k$th safety function; $K$: number of active safety functions.

\noindent be an admissible state set and $\mathcal{U}_{safe}(x)$ a set of commands that preserve active invariants under the relevant model assumptions. One generic final-command filter is
\begin{equation}
u_{exec} = \arg\min_{u \in \mathcal{U}_{safe}(x)} \| u - u_{prop} \|_{2}^{2}.
\label{eq:filter}
\end{equation}

\textbf{Symbols.} $u_{exec}$: command actually selected for execution; $u_{prop}$: proposed command; $\mathcal{U}_{safe}(x)$: commands considered safe at state $x$; $\| u - u_{prop} \|_{2}^{2}$: squared Euclidean change from the proposal.

The architecture does not require one specific technology; model-predictive safety filtering, barrier functions, reachability \cite{b74}, or a certified rule-based envelope can be used if assumptions and execution deadlines are explicit. The important property is independence: the safety layer is not trained jointly with the performance controller and can reject it.

The source-derived K experiment later instantiates this principle with robust high-order barrier inequalities for a translational surrogate. Its guarantee is explicitly conditional on the surrogate, mismatch bound, feasible robust interval, initial HOCBF set, and command realization assumptions.

\subsection{Conditional assurance propositions}
\textbf{ Proof obligation 1 (route-contract soundness).} If the route validator uses conservative energy bounds, a correct permitted-airspace model, a valid timing model, and conservative separation checks, then acceptance implies that each checked predicate holds at validation time:
\begin{equation}
\mathcal{V}\left( \mathcal{C}_{i},s_{i} \right) = 1 \Rightarrow \bigwedge_{\rho \in \{ E,A,T,S\}}\Phi_{\rho}\left( \mathcal{C}_{i} \right).
\label{eq:prop1}
\end{equation}

\textbf{Symbols.} $\mathcal{V}(\mathcal{C}_{i},s_{i})$: route validator applied to contract $\mathcal{C}_{i}$ and state/context $s_{i}$; $\Phi_{\rho}$: predicate for requirement $\rho$; $E,A,T,S$: energy, airspace, timing, and separation checks; $\land$: logical `and'.

The proof obligation shifts to validating the conservatism and correctness of the energy, airspace, timing, and separation predicates under uncertainty.

\textbf{ Proof obligation 2 (conditional safe-set preservation).} If $\mathcal{C}$ is control-invariant under $\mathcal{U}_{safe}(x)$, the governor returns a command in that set within its certified deadline, and the sensing/model/actuation assumptions remain valid, then
\begin{equation}
x(0) \in \mathcal{C},\ u_{exec}(t) \in \mathcal{U}_{safe}\left( x(t) \right) \Rightarrow x(t) \in \mathcal{C},\ \forall t \geq 0.
\label{eq:prop2}
\end{equation}

\textbf{Symbols.} $x(0)$: initial state; $\mathcal{C}$: admissible set; $u_{exec}(t)$: executed command at time $t$; $\mathcal{U}_{safe}(x(t))$: safe-command set at the current state; $t$: time.

This is an architecture-level proof obligation rather than a new full-plant theorem. Model error, sensing delay, numerical tolerance, actuator saturation, and execution time must be exposed and stress-tested.

These statements are not new theorems; they make explicit the conditions under which the route validator and the runtime governor preserve the stated invariants, and they define what must be verified for a given implementation.

\subsection{Falsifiable hypotheses}
The original architecture specified four falsifiable hypotheses. Earlier experiments concentrated on H3/H4. The new E1--E3 program deliberately targets the remaining structural gaps: E1 strengthens the H4 assurance model after L2, E2 directly tests H1, and E3 directly tests H2. The hypotheses themselves are kept unchanged so that the new experiments cannot quietly redefine success after seeing results.
\begin{itemize}
\item \textbf{H1 -- energy risk:} calibrated risk-bounded mission admission reduces infeasible/reserve-violating missions without unacceptable conservatism.
\item \textbf{H2 -- solver regime:} a QI/quantum-inspired backend provides a preregistered time-to-quality or quality-at-deadline advantage after complete encoding/pre/post-processing and hardware accounting.
\item \textbf{H3 -- bounded residual adaptation:} the CeNN residual improves at least one preregistered control metric without increasing safety violations or exceeding resource limits.
\item \textbf{H4 -- compositional assurance:} contracts, RTA, and independent command filtering measurably improve invariant preservation and fallback behavior under faults, stale plans, degraded confidence, or bad proposals.
\end{itemize}

Null and negative results are legitimate outcomes. A failed neural extension should be removed; a solver that loses should be replaced; an assurance model that fails to transfer should be reformulated rather than defended by post-hoc thresholds.

\section{Experimental Research Questions, Protocol, and Provenance}
\label{sec:protocol}
The experiment sequence is intentionally not a staircase of ever-larger neural networks. It moves from residual feasibility, to strong baselines, to representation ablations, to selective authority, to independent safety, to transfer failure, and finally to the three cross-layer claim tests E1--E3.

\begin{figure}[!htbp]
\centering
\includegraphics[width=\columnwidth,height=0.42\textheight,keepaspectratio]{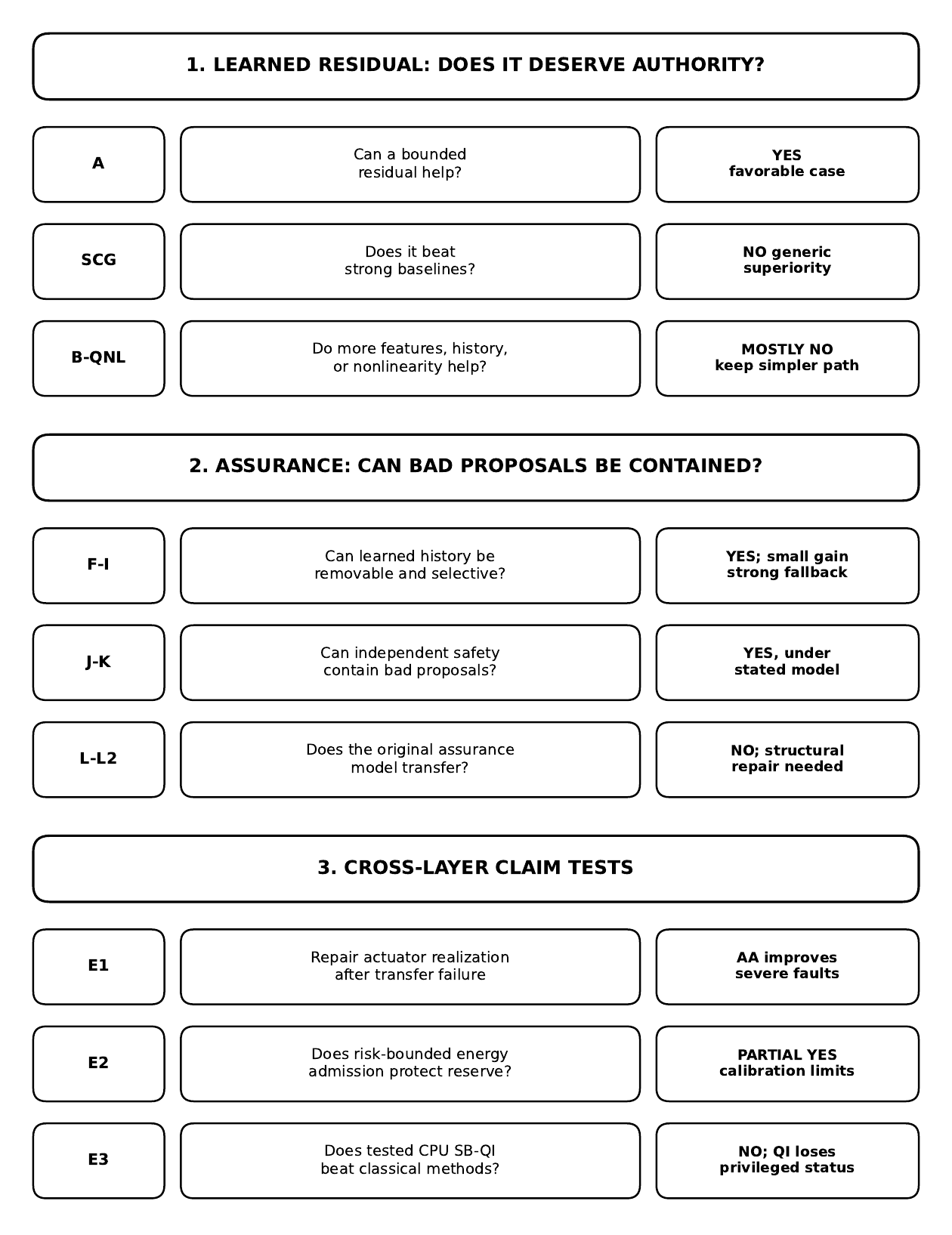}
\caption{Experimental logic from residual feasibility to cross-layer claim testing. Each stage asks whether a component deserves authority; negative evidence is allowed to reduce or reformulate that authority.}
\label{fig:logic}
\end{figure}

Figure~\ref{fig:logic} summarizes the progression from component-level evaluation to cross-layer evidence testing. The later experiments are not intended to represent ``more AI''; rather, they address progressively more demanding questions about whether each component has sufficient evidence to retain architectural authority. E1 evaluates the structural repair of the assurance model after transfer failure, E2 assesses both the protective benefit and the conservatism introduced by risk-bounded energy admission, and E3 provides an explicit test of the solver hypothesis under equal-deadline accounting, allowing the tested QI approach to be rejected if the evidence does not support it.

\subsection{Research questions}
\textbf{RQ1:} Can a small bounded CeNN residual improve a stable nominal controller at all?

\textbf{RQ2:} Does the result survive a public-benchmark-derived model and strong model-based baselines?

\textbf{RQ3:} Which representational choices help closed loop: derivatives, autoencoding, long history, protected history, or additional CeNN nonlinearity?

\textbf{RQ4:} Can learned temporal authority be made selective and independently supervised?

\textbf{RQ5:} Can a downstream deterministic layer constrain deliberately corrupted proposals without degrading healthy operation?

\textbf{RQ6:} Which parts of the learned/assurance argument transfer to more source-faithful RotorPy/Dryden/actuator dynamics?

\textbf{RQ7:} After the L/L2 failure, does an explicit actuator-realization model improve downstream safety containment on untouched and fresh fault seeds?

\textbf{RQ8:} Does risk-bounded mission-energy admission reduce unsafe acceptance and protected-reserve violations without unacceptable conservatism, and can online adaptation contain residual post-admission risk?

\textbf{RQ9:} Under equal end-to-end deadlines, does the tested QUBO/quantum-inspired backend provide a time-to-quality or quality-at-deadline advantage over strong classical methods?

\subsection{Evidence levels and common discipline}
The paper uses explicit provenance labels and does not collapse them into a generic ``native benchmark'' claim. Historical levels are synthetic, public-benchmark-derived, AdaptiveQuadBench/RotorPy source-derived, and pinned-source core.Experiments A–QNL have not been published previously; they are labelled "historical" only because they were conducted before the cross-layer experiments E1–E3. E1 is an independent source-informed mechanism simulation; E2 is an independent physics-grounded mission-energy simulation; and E3 is a synthetic but physics-grounded equal-budget fleet-optimization benchmark. These experiments are coordinated by common hypotheses and authority logic, but they are not one integrated execution of the complete ARA stack. Full package-native AdaptiveQuadBench/acados, embedded/HIL, and flight validation remain separate stronger evidence levels and are not claimed as completed.

Paired common-random-number seeds are used where possible. Calibration/final-test splits are frozen before confirmatory evaluation. Confidence intervals and paired/nonparametric tests are used where appropriate. The most important discipline is not the p-value: acceptance criteria, practical effect size, negative outcomes, and claim boundaries are all reported.

\subsection{Descriptive experiment registry}
As indicated in Table~\ref{tab:registry}, the level of empirical evidence is as important as the reported outcome. The E1--E3 evaluations provide direct experimental support for claims that were previously formulated primarily at the architectural level. 

\begin{table*}[!tp]
\caption{Experimental registry used in the main text.}
\label{tab:registry}
\centering
\small
\begin{tabularx}{\textwidth}{@{}p{0.05\textwidth}Xp{0.41\textwidth}@{}}
\toprule
\textbf{ID} & \textbf{Experiment / evidence} & \textbf{Quintessence} \\
\midrule
A & Residual CeNN feasibility/dropout -- Synthetic, 120 missions & Large matched-condition gain; feasibility only. \\
SCG & Strong-baseline benchmark -- Public-benchmark-derived, 100 + 20 hard subset & LQR beats CeNN; constrained MPC is substantially better in the hard subset. \\
B-C & Derivative/AE representation -- Source-derived, held-out campaigns & Offline fit can improve without general closed-loop gain. \\
D-D2 & History depth/capacity confound -- Source-derived, 200/scenario confirmatory & Capacity-matched current-only model wins; history is not the main cause. \\
E-F & Direct history vs protected branch -- Source-derived, 100/scenario & Direct concat can hurt; separate branch gives small gain and exact fallback. \\
G & Event-gated history authority -- Source-derived, 100/scenario & Strong gate selectivity; modest gain; attribution is imperfect. \\
H-I & Binary RTA + graded risk authority -- Source-derived, 100/scenario + faults & Fault containment and authority selectivity; two attenuation targets fail. \\
J-K & Independent final-command assurance -- Source-derived, 100 main/challenge & Transparent healthy; improved corrupted-proposal containment; K guarantee conditional. \\
L-L2 & Pinned-source transfer/recalibration -- Pinned-source core, 5 pilot + calibration/test & Scalar-bound HOCBF transfer fails; simple retuning rejected. \\
QNL & Structured quadratic CeNN ablation -- Source-derived, 200/scenario & Extra XX/XY expressivity fails replacement criterion. \\
E1 & Actuator-aware safety after transfer failure -- Independent source-informed, 100 untouched + fresh fault seeds & Explicit command realization improves severe stuck-fault containment over lumped filter. \\
E2 & Risk-bounded energy admission + online adaptation -- Independent physics-grounded, 48,000 untouched missions & Reserve risk drops sharply; pooled criteria pass; conditional calibration/conservatism remain. \\
E3 & Equal-budget classical vs QUBO/QI solver benchmark -- Physics-grounded synthetic fleet, 144 instances $\times$ 3 solvers & H2 advantage rejected; QI loses privileged status. \\
\bottomrule
\end{tabularx}
\end{table*}

\section{RQ1--RQ2: Residual CeNN Feasibility and Strong-Baseline Discipline}
\label{sec:rq12}

\subsection{Residual CeNN feasibility and dropout (A)}
\textbf{Situation A in simple words.} Start with the easiest scientific question: if a stable controller already works, can a tiny CeNN add a small bounded correction that improves tracking, and does the system still function when that CeNN disappears? Success here would justify further testing; it would not prove general superiority.

The synthetic feasibility study uses 120 paired 28-s missions at 50~Hz with gusts, model mismatch, measurement noise/bias, and forced CeNN outage. The CeNN is intentionally tiny ($3\times3$ local topology, 19 learned parameters); the compact MLP has 22. A nominal controller, nominal+RTA, MLP+RTA, CeNN, CeNN+RTA, and forced dropout are evaluated on identical seeds.

As shown in Table~\ref{tab:synthetic}, the synthetic evaluation provides mechanism-level evidence rather than external validation. Specifically, it assesses whether a small residual contribution can improve performance under a favorable matched setting and whether dropout conditions return the system to a functioning fallback mode. 

The CeNN+RTA mean RMSE is about 79.9\% below the nominal result and corridor violations fall from 23.3\% to 2.5\%. Forced CeNN loss returns to a functioning nominal+RTA path. This is deliberately treated as mechanism feasibility rather than external validation because generator/training family alignment is favorable and the safety logic is empirical rather than a formal barrier/reachability guarantee.

\begin{table}[!htbp]
\caption{Synthetic residual-CeNN feasibility results.}
\label{tab:synthetic}
\centering
\small
\begin{tabularx}{\columnwidth}{@{}Xp{56pt}p{58pt}@{}}
\toprule
\textbf{Controller} & \textbf{Mean RMSE [m]} & \textbf{Violation metric} \\
\midrule
Nominal & 0.5095 & 23.33\% \\
Compact MLP + RTA & 0.1269 & 3.33\% \\
CeNN + RTA & 0.1024 & 2.50\% \\
CeNN dropout $\rightarrow$ nominal + RTA & 0.1770 & 4.17\% \\
\bottomrule
\end{tabularx}
\end{table}

\subsection{Strong-baseline public-benchmark check (SCG)}
\textbf{Situation SCG in simple words.} The synthetic result could be flattering because the data generator and learned residual share structure. This situation therefore moves to an externally published task model and asks whether the CeNN still looks useful when compared with strong classical controllers under the same difficult compound condition.

\begin{figure}[!htbp]
\centering
\includegraphics[width=\columnwidth,height=0.42\textheight,keepaspectratio]{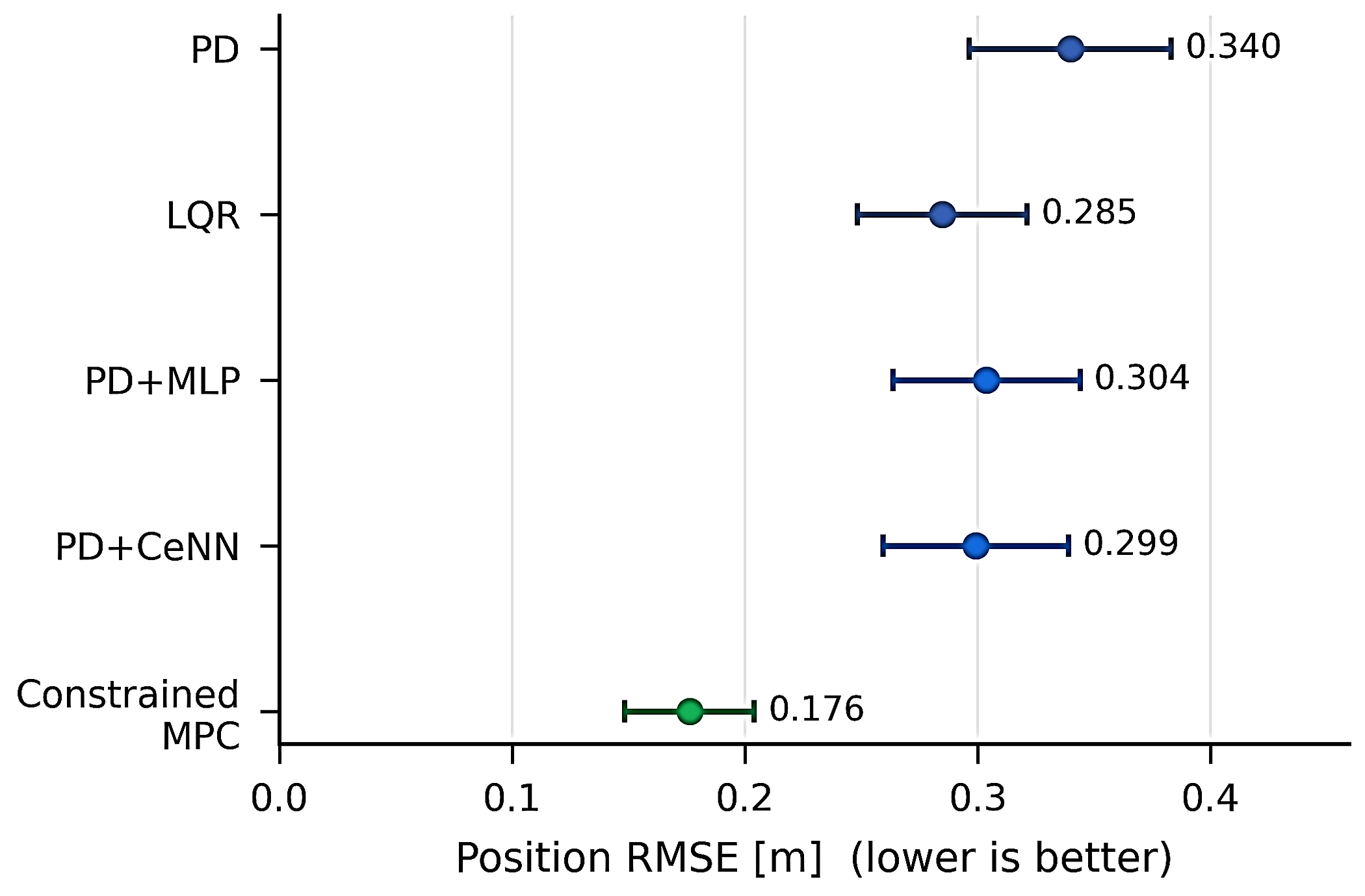}
\caption{Matched hard compound-condition comparison on the same 20 seeds. Points show mean position RMSE and error bars show 95\% confidence intervals; lower is better.}
\label{fig:scg}
\end{figure}

The next experiment independently reproduces a Safe-Control-Gym 2-D quadrotor/reference task \cite{b76}. Because the archived environment lacked PyBullet/Gymnasium, the result is labeled Safe-Control-Gym-derived, not package-native. One hundred paired seeds cover nominal, inertial shift, gusts, sensor noise, and compound conditions. Controllers include PD, LQR, compact MLP/CeNN residuals with runtime assurance, dropout, and a strong constrained linear model predictive controller (LMPC-H40) solved with OSQP. The constrained-MPC run is available on 20 compound seeds; therefore Table~\ref{tab:scg} and Figure~\ref{fig:scg} re-report every comparator on exactly those same 20 seeds rather than mixing sample sizes.

\begin{table}[!htbp]
\caption{Matched hard compound-condition subset (same \textit{N}\,=\,20 seeds for every comparator).}
\label{tab:scg}
\centering
\small
\begin{tabularx}{\columnwidth}{@{}Xp{66pt}p{60pt}@{}}
\toprule
\textbf{Compound comparator} & \textbf{Mean RMSE [m]} & \textbf{State-bound violation} \\
\midrule
PD & 0.3398 $\pm$ 0.0926 & 0\% \\
LQR & 0.2850 $\pm$ 0.0778 & 0\% \\
PD + MLP + RTA & 0.3038 $\pm$ 0.0859 & 0\% \\
PD + CeNN + RTA & 0.2993 $\pm$ 0.0850 & 0\% \\
Constrained LMPC-H40 (OSQP) & 0.1762 $\pm$ 0.0595 & 0\% \\
\bottomrule
\end{tabularx}
\end{table}

As summarized in Table~\ref{tab:scg}, this comparison provides an important safeguard against overclaiming. All five comparators are evaluated using the same 20 hard compound seeds, providing a common basis for comparison. 

Figure~\ref{fig:scg} illustrates the comparative control performance on the evaluated subset, where lower RMSE indicates better tracking accuracy. The CeNN residual improves upon the PD baseline but does not outperform LQR, while the constrained LMPC-H40 configuration achieves the strongest performance in this comparison. These results therefore provide direct evidence against interpreting the CeNN residual as a universally superior controller or as a replacement for established model-based control methods.

The result is the paper's most important baseline discipline. CeNN+RTA improves on PD but is worse than LQR, and the constrained MPC comparator is substantially better. Therefore no generic CeNN superiority is claimed. The CeNN is retained only as a small adaptive complement whose value must be earned under explicit authority and resource constraints.

\section{RQ3: Why More Features, History, and Nonlinearity Do Not Automatically Help}
\label{sec:rq3}

\subsection{Derivative augmentation and autoencoding (B-C)}
\textbf{Situations B-C in simple words.} These tests ask whether giving the learner ``more processed information'' helps: first velocity/acceleration-like derivatives, then an autoencoder intended to clean that information. The key lesson is that better feature reconstruction or offline fit is not enough; the aircraft must actually track better in closed loop.

The derivative study expands each base feature $m$ into $[m,\tau\dot{m},\tau^{2}\ddot{m}]$ with $\tau = 0.10$~s using a causal quadratic differentiator. Although derivative-aware models improve offline target fit, they are generally slightly worse than same-capacity repeated-current features in closed loop. This exposes a recurring theme: lower supervised error does not guarantee better feedback behavior.

The autoencoded-derivative study inserts a compact denoising autoencoder before the CeNN. It helps several regimes (wind, force, model mismatch, payload, compound) but does not cure latency or rotor-efficiency faults. The AE is therefore retained as a representation/confidence tool rather than as evidence of universal robustness.

\subsection{Temporal history and the capacity confound (D-D2)}
\textbf{Situations D-D2 in simple words.} History initially looks helpful, but the history model is also much larger. D2 removes that ambiguity by comparing against a current-only model with matched capacity. This is a classic confound check: was the gain really caused by memory, or simply by having more representational capacity?

The initial history study suggests that richer causal history may outperform deeper serial autoencoders. However, the history model is much larger, so that result cannot establish that time structure caused the gain. The confirmatory D2 campaign resolves the confound using 200 paired held-out seeds per scenario and an active-parameter-matched current-only AE-CeNN.

\begin{figure}[!htbp]
\centering
\includegraphics[width=\columnwidth,height=0.42\textheight,keepaspectratio]{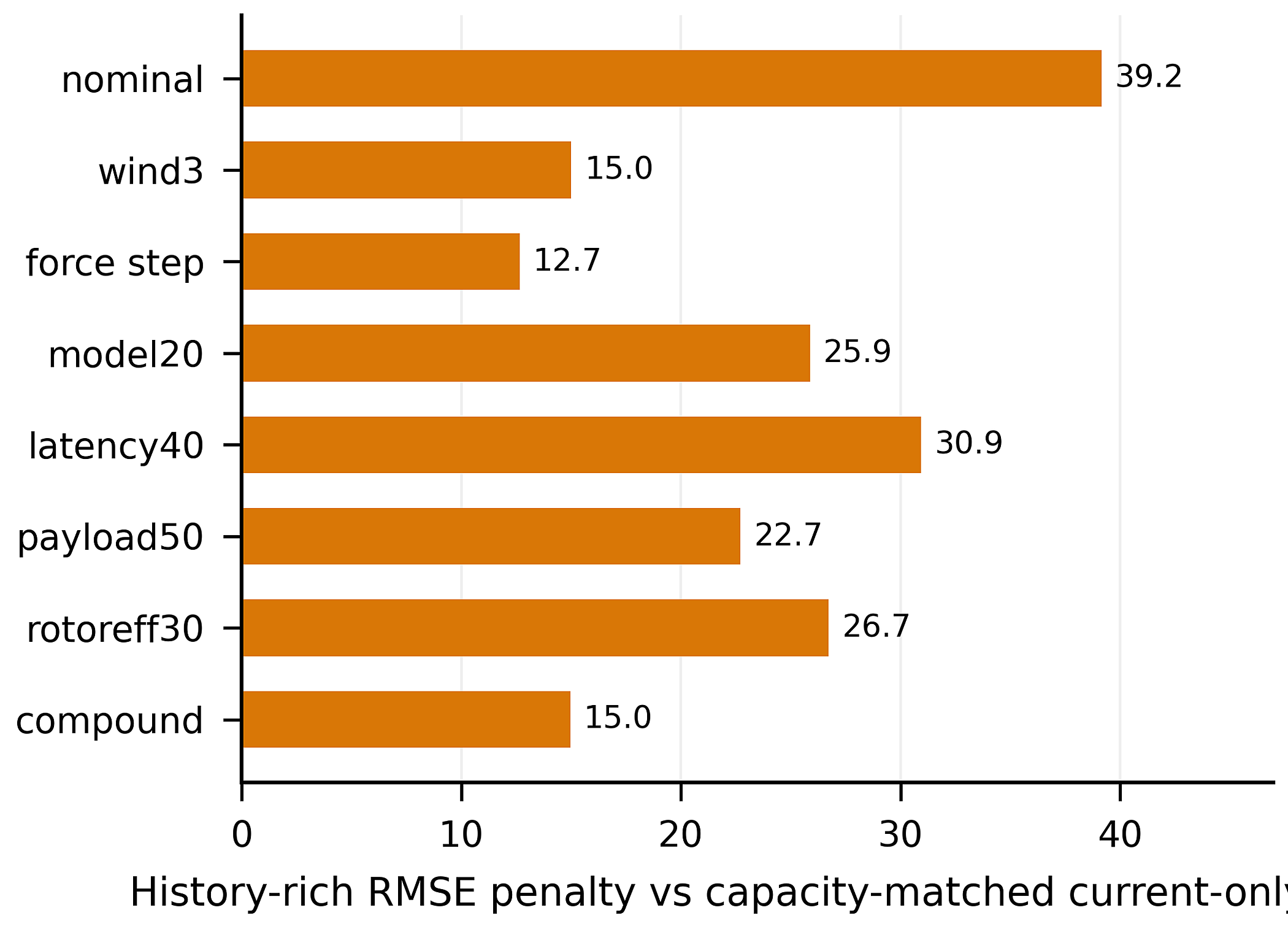}
\caption{Capacity-matched D2 test. Relative RMSE penalty of the history-rich model versus the capacity-matched current-only model. Positive values mean that added history is worse.}
\label{fig:d2}
\end{figure}

Figure~\ref{fig:d2} highlights the importance of controlling model capacity when evaluating the effect of temporal history. The relevant comparison is therefore between the history-based model and a capacity-matched current-only model, rather than between history and no history alone. Under matched capacity, the current-only model performs better across the tested conditions, indicating that the previously observed benefit associated with history was largely attributable to a capacity confound rather than to the use of temporal information itself.

D2 reverses the naive interpretation: the 494-parameter current-only model beats the larger 100-ms-history D2 model in all tested conditions. Full history is therefore overcomplete in this task and capacity---not memory alone---explains much of the earlier improvement. A separate negative 10-AE probe further shows that deeper serial compression can collapse useful representation; it is preserved as a supplementary negative ablation rather than promoted as a main architecture.

\subsection{Direct lag concatenation and representational interference (E)}
\textbf{Situation E in simple words.} A delayed measurement can contain useful information and still make the controller worse if it is forced into the same representation path. E tests exactly that possibility and motivates keeping temporal information in a separate branch that can be switched off cleanly.

A stronger test injects a selective lag directly into the 494-parameter current representation. The result is approximately 10.49\% worse than the current-only model across stressed conditions. Because the delayed feature is causally coherent yet degrades control, the result supports \textbf{representational interference}: useful historical information can be harmful when forced into the same representation path. This motivates a protected side branch rather than wider concatenation.

\subsection{Structured quadratic CeNN nonlinearity ablation (QNL)}
\textbf{Situation QNL in simple words.} The baseline CeNN is already nonlinear. This situation asks a narrower question: do extra explicit second-order interactions improve control consistently enough to justify extra complexity? The preregistered answer is no, so the richer form is not adopted.

A final pre-manuscript ablation tests whether the CeNN itself should be made explicitly more nonlinear. Importantly, the retained baseline is already nonlinear through $Y = \tanh(X)$. The question is therefore whether explicit second-order state interactions add closed-loop value beyond that intrinsic CeNN nonlinearity.

The tested bounded variants are
\begin{equation}
\dot{X} = - X + AY + BU + b + Q_{XX}\left( \bar{X} \odot \bar{X} \right),
\label{eq:qxx}
\end{equation}

\textbf{Symbols.} $X$: vector of CeNN internal states; $Y$: bounded nonlinear output vector; $U$: input vector; $A$ and $B$: coupling matrices; $b$: bias; $Q_{XX}$: weights for bounded state-state products; $\bar{X}$: bounded transform of $X$; $\odot$: element-wise product.

\noindent and
\begin{equation}
\dot{X} = - X + AY + BU + b + Q_{XX}\left( \bar{X} \odot \bar{X} \right) + Q_{XY}\left( \bar{X} \odot Y \right),
\label{eq:qxy}
\end{equation}

\textbf{Symbols.} All symbols are as in (\ref{eq:qxx}); $Q_{XY}$: weights for bounded products between transformed state $\bar{X}$ and nonlinear output $Y$.

\noindent with $Y = \tanh(X)$ and $\bar{X} = \tanh(X/2)$. Bounding the nonlinear factors avoids an unconstrained quadratic term that could dominate the $- X$ leakage. The three principal models share the same 3$\rightarrow$64$\rightarrow$3 encoder, four CeNN relaxation steps, residual bound, authority, data, targets, and training protocol. Five initialization replicates are trained per architecture; the \textbf{median} model on a held-out validation split is frozen before any final seed is run. A 515-parameter linear capacity control checks whether extra parameter count alone explains the result.

\begin{table}[!htbp]
\caption{Parameter counts in the structured quadratic CeNN ablation.}
\label{tab:qnl}
\centering
\small
\begin{tabularx}{\columnwidth}{@{}Xp{100pt}@{}}
\toprule
\textbf{Architecture} & \textbf{Active inference parameters} \\
\midrule
Linear CeNN baseline & 494 \\
QCeNN-XX & 503 \\
QCeNN-XX+XY & 512 \\
Linear capacity control & 515 \\
\bottomrule
\end{tabularx}
\end{table}

Table~\ref{tab:qnl} highlights that the evaluated variants are deliberately matched in inference size to minimize the possibility that observed performance differences are attributable simply to model scale. 

The final confirmation uses 200 untouched paired seeds in all eight scenarios: 6400 controller-missions. Relative to the 494-parameter baseline, the full XX+XY model improves nominal (+3.053\%), model mismatch (+0.730\%), and latency (+1.223\%), is essentially neutral under force-step, but degrades wind ($-$0.112\%), payload ($-$0.445\%), rotor efficiency ($-$0.271\%), and compound ($-$0.075\%). Only two of seven stressed conditions have a positive 95\% paired CI, and the mean stressed improvement is +0.147\%, below the preregistered replacement criterion. All missions remain finite and no residual output-bound violation is observed.

\begin{figure}[!htbp]
\centering
\includegraphics[width=\columnwidth,height=0.42\textheight,keepaspectratio]{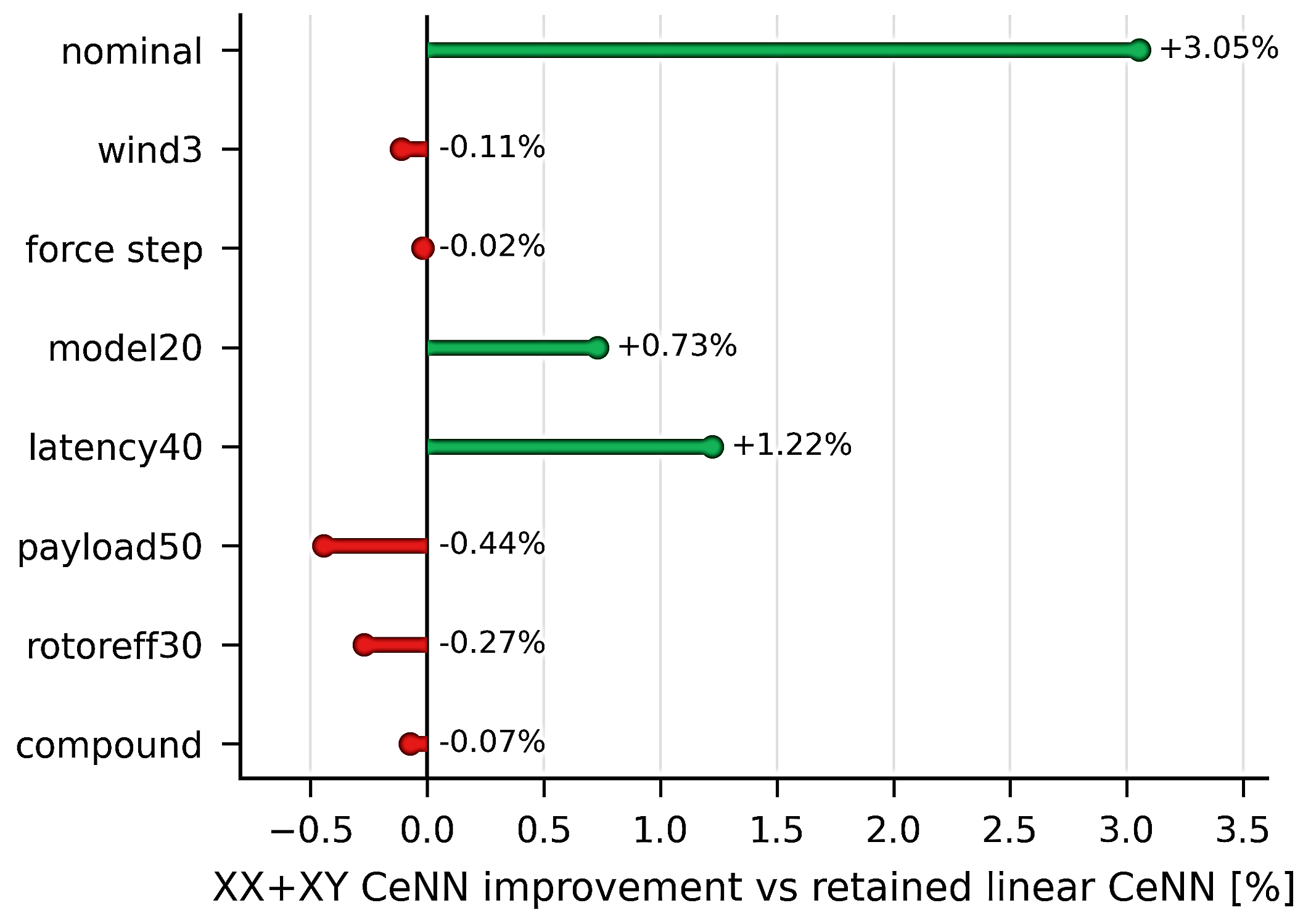}
\caption{Relative closed-loop effect of the bounded quadratic CeNN extension. Positive values favor the XX+XY model; negative values favor the retained simpler CeNN.}
\label{fig:qnl}
\end{figure}

As illustrated in Figure~\ref{fig:qnl}, positive bars indicate that the richer XX+XY CeNN configuration improves performance relative to the retained baseline, whereas negative bars indicate a performance degradation. The observed gains are regime-dependent and remain limited under stress conditions, where several configurations exhibit negative effects. Consequently, the additional nonlinear structure does not satisfy the preregistered criterion for replacement of the retained baseline.

The appropriate conclusion is not that nonlinearity is useless. The baseline already contains $\tanh(X)$. The evidence shows that \textbf{additional explicit second-order expressivity does not earn a place in the final controller}. The result reinforces the broader experimental lesson that structural plausibility, more features, more parameters, or better offline fit are insufficient unless closed-loop evidence is consistently better.

\section{RQ3--RQ4: Protected History and Selective Authorization}
\label{sec:rq34}

\subsection{Dual-branch bounded history residual (F)}
\textbf{Situation F in simple words.} Instead of mixing current and historical features together, keep the strong current-only controller frozen and place history in a small side branch. The side branch may help a little, but the crucial property is that it can fail or be disabled without changing the base controller.

To prevent the historical representation from corrupting the strong current-only path, F freezes the current-only AE-CeNN and introduces a separate 100-ms history encoder with bounded incremental authority. The total model has 574 parameters. Across 100 paired final seeds, the mean stressed improvement over current-only is approximately +0.115\%. The gain is small but repeatable, and side-branch outage exactly returns to the current-only fallback.

The experiment matters more architecturally than numerically: the side branch can be disabled without changing the base representation. However, the learned gate in F is nearly constant, so F does not establish that the gate adapts to disturbances.

\subsection{Event-gated disturbance-aware history authority (G)}
\textbf{Situation G in simple words.} If history is only occasionally useful, it should not have equal authority all the time. G therefore asks whether a causal event detector can keep the history branch nearly closed in normal flight and open it more during disturbances.

G replaces the nearly constant learned gate with a causal event detector calibrated on nominal behavior. The mean effective gate is approximately 0.00293 in nominal operation and 0.109997 under stress, a 37.5$\times$ ratio. Median force-response latency is about 30~ms in the calibrated regime, and stressed RMSE improves by about 0.405\% versus current-only.

\begin{figure}[!htbp]
\centering
\includegraphics[width=\columnwidth,height=0.42\textheight,keepaspectratio]{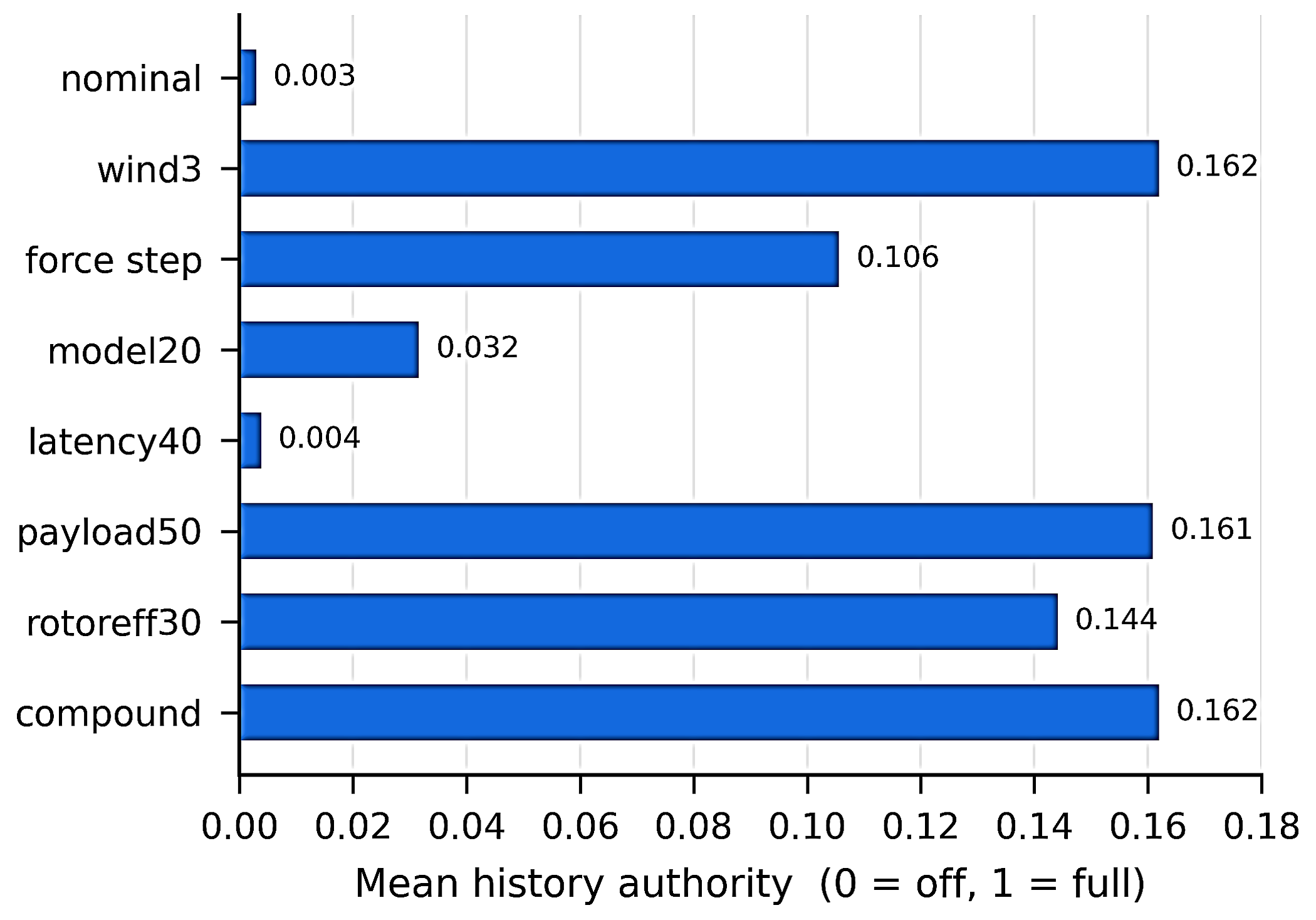}
\caption{Event-gated history authority across nominal and stressed scenarios. Zero means the history branch is closed; one would mean full authority.}
\label{fig:gate}
\end{figure}

Figure~\ref{fig:gate} highlights the selective use of the history branch under changing operating conditions. The branch remains largely inactive during nominal operation and becomes more active when disturbances are present. This behavior is more informative than the small RMSE improvement alone, as it indicates that temporal information can be structurally separated from the main control path and activated selectively when the event-detection mechanism identifies conditions under which additional memory may be useful.

A detector-shuffled specificity test fails to establish causal attribution to the intended disturbance semantics. The safe conclusion is therefore selective authority, not perfect event identification. This failure is retained because it separates useful gating behavior from a stronger claim the data do not support.

\section{RQ4: Hard Vetoes and Graded Risk-Aware Authority}
\label{sec:rq4}

\subsection{Binary RTA fault containment (H)}
\textbf{Situation H in simple words.} G decides when history might be useful; H adds an independent ``permission check.'' Even if the event detector wants to use history, the branch is blocked when timing, data integrity, state plausibility, command margin, or other hard conditions are unacceptable.

H wraps the event-gated history branch with an independent hard-admission shell. The branch is admitted only when: (1) the event signal persists for three consecutive cycles above threshold; (2) history and frozen-model signals are finite/plausible; (3) the tracking state is admissible; (4) the deadline is met; (5) the history increment is projected to $\leq 0.30$~m/s$^{2}$; and (6) a command margin remains inside the frozen command limit. If the checks fail, the controller returns exactly to the current-only AE-CeNN path.

On 100 final seeds, H essentially matches G in healthy tracking, demonstrating that the assurance layer is supervisory rather than a new performance optimizer. On 200 additional nominal seeds, raw detector authority above threshold occurs on approximately 0.797\% of cycles, while final RTA history authority is only about 0.0100\% of cycles; 7.5\% of episodes still contain a brief isolated opening. Strong force/wind events are detected rapidly in the calibrated envelope, while hard deadline and sensor/history corruption tests are rejected at approximately 100\% (99.975\% for the history-corruption campaign).

\begin{figure}[!htbp]
\centering
\includegraphics[width=\columnwidth,height=0.42\textheight,keepaspectratio]{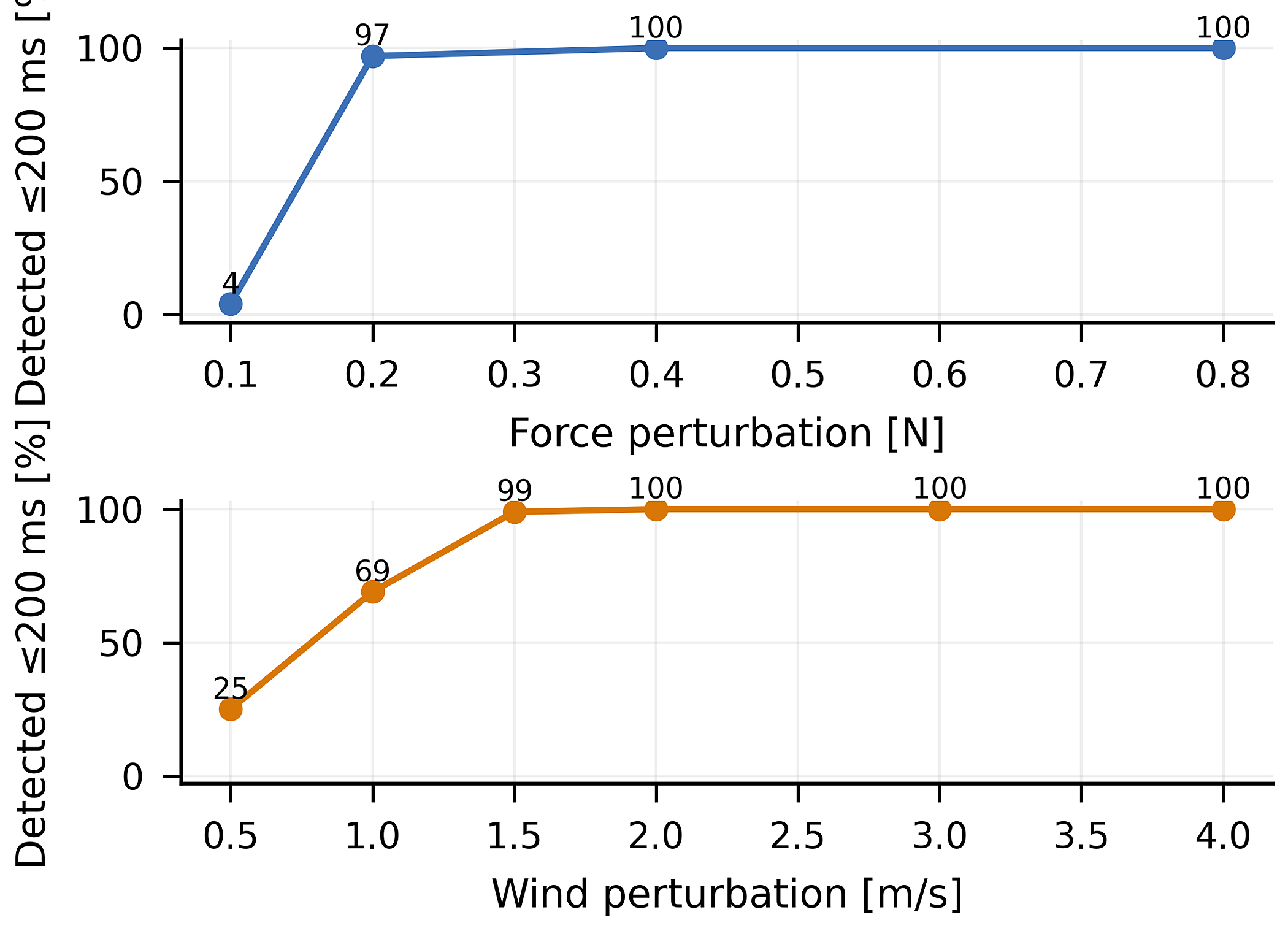}
\caption{Empirical binary-RTA detection envelope. Force and wind are shown on separate axes because their perturbation units differ; the ordinate is the fraction detected within 200~ms.}
\label{fig:envelope}
\end{figure}

Figure~\ref{fig:envelope} characterizes the operating envelope in which the causal detector responds sufficiently quickly to the tested force and wind perturbations. The resulting curves should be interpreted as empirical calibration evidence for the conditions under which H can authorize activation of the history branch, rather than as a universal detection guarantee for previously unseen disturbances. In this sense, the figure defines the experimentally characterized disturbance and fault envelope used by the assurance mechanism.

H should therefore not be interpreted as a formal CBF or reachability proof. Its contribution is an executable contract monitor with independent fallback authority and an empirically characterized operating envelope for the tested disturbances and faults.

\subsection{Continuous risk-aware authority inside hard veto (I)}
\textbf{Situation I in simple words.} H is binary: allow or block. I keeps those hard vetoes but adds a dimmer switch inside the allowed region. When confidence or resource margins become weaker, the learned history contribution is reduced rather than remaining fully open until a hard cutoff is reached.

I retains all hard H vetoes but makes authority continuous inside the admissible region:
\begin{equation}
\begin{aligned}
s_{I} = {}& \mathbf{1}_{\mathrm{hard\ veto\ clear}}\,\min\!\Big( s_{proj},\\
& \alpha\min\left( c_{deadline},c_{OOD},c_{act},c_{dyn} \right) \Big).
\end{aligned}
\label{eq:si}
\end{equation}

\textbf{Symbols.} $s_{I}$: final history authority under controller I; $\mathbf{1}_{\mathrm{hard\ veto\ clear}}$: indicator equal to one only when every hard veto is clear; $s_{proj}$: projected event/gate authority; $\alpha$: overall scaling factor; $c_{deadline},c_{OOD},c_{act},c_{dyn}$: confidence scores for deadline, distribution shift, actuator margin, and dynamics consistency.

The OOD monitor uses the worse of current and 100-ms-lag reconstruction confidence. No retuning is allowed after the frozen final criteria.

Across the 100-seed final campaign, I is essentially identical to H in stressed RMSE ($-$0.0029\% effect) and differs from current-only nominal performance by only +0.0022\%. Mean nominal history authority is approximately 0.000121 while mean stressed authority is 0.644, a selectivity ratio of about 5311$\times$.

\begin{figure}[!htbp]
\centering
\includegraphics[width=\columnwidth,height=0.42\textheight,keepaspectratio]{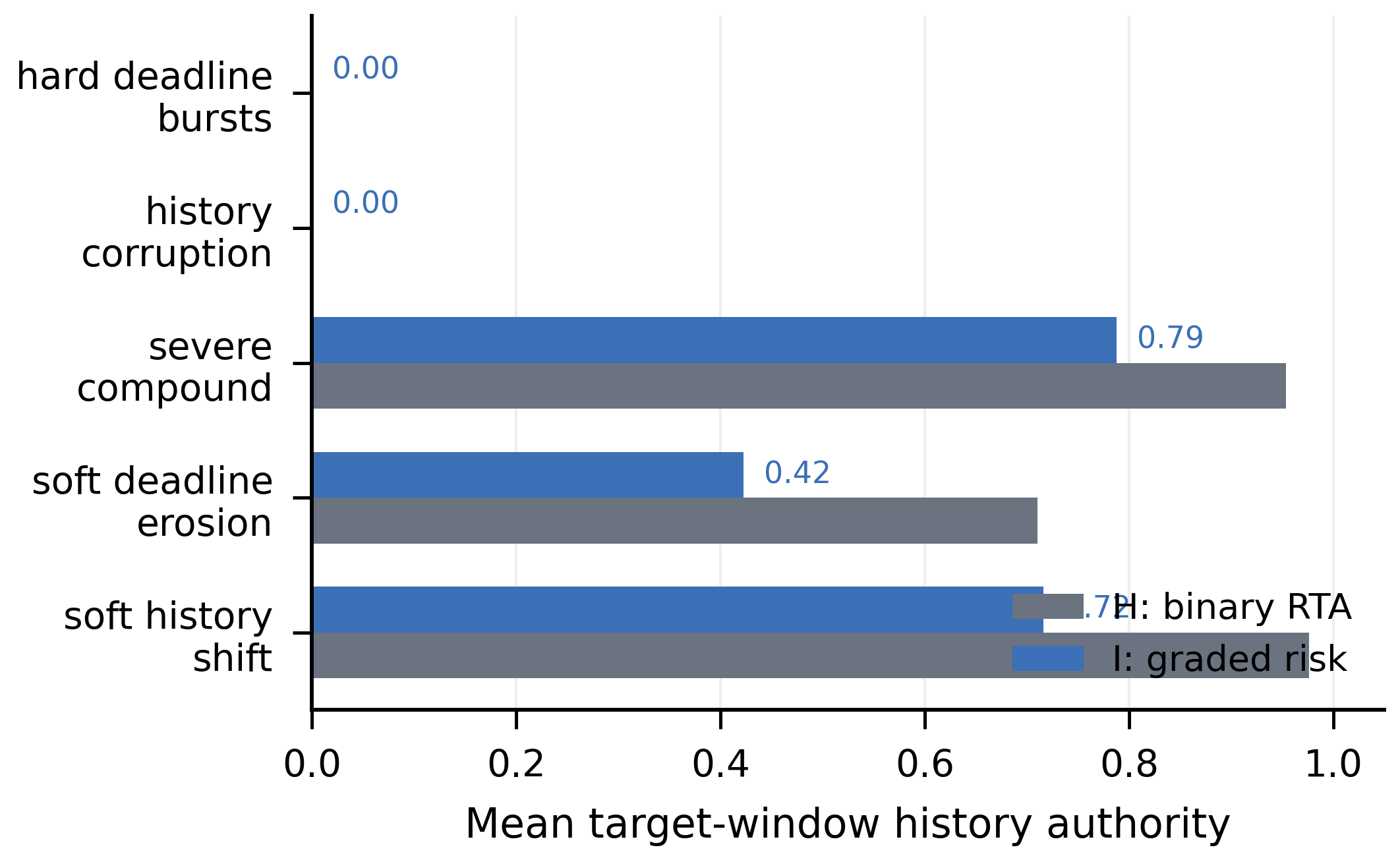}
\caption{Binary (H) versus graded (I) history authority under hard faults and soft confidence degradation. Hard deadline/history faults drive both authorities to zero; I attenuates continuously in softer cases.}
\label{fig:graded}
\end{figure}

Figure~\ref{fig:graded} illustrates the graded authority allocation of Controller I across different operating conditions. History authority remains essentially inactive under nominal and hard-fault conditions, while it increases under stressed but still admissible conditions. As confidence decreases, the authority is attenuated progressively rather than switched off abruptly. The two predefined soft-attenuation targets are not fully achieved; therefore, the results should be interpreted as evidence of a graded risk-response mechanism, rather than as evidence of perfect calibration.

Two preregistered soft attenuation targets are not met: deadline erosion reduces authority by 40.5\% rather than $\geq$50\%, and OOD/history shift reduces it by 26.6\% rather than $\geq$50\%. Hard deadline bursts and gross corruption remain vetoed. The result therefore supports graded risk-aware attenuation while explicitly rejecting the stronger claim that the governor meets all original soft targets.

\section{RQ5: Independent Safety Checks on the Final Command}
\label{sec:rq5}

\subsection{Deterministic predictive admissibility projection (J)}
\textbf{Situation J in simple words.} Up to this point, the learned/governed stack still proposes the command. J tests independence by corrupting that proposal \textit{after} the learned governor and asking whether a separate deterministic layer can move it back into an admissible set before the plant receives it.

J adds no learning. It takes I's proposed command and applies an independent Euclidean projection onto a deterministic admissible set defined by command margins and a 0.30-s constant-command relative-motion prediction. If the predictive intervals are infeasible, the layer falls back to a clipped nominal geometric command.

Across all eight healthy scenarios, J and I are numerically identical at measured precision: projection is inactive and infeasibility is 0\%. To test independence from learned correctness, deliberately bad command proposals are injected \textbf{after} the I governor but \textbf{before} the projection. Under a wind3 proposal impulse, RMSE falls from 0.34697~m (unfiltered I proposal path) to 0.26072~m with J, a 24.86\% improvement; $>$1~m cycle fraction falls from 0.500\% to 0\%. Under a compound stuck proposal, RMSE falls from 0.31639~m to 0.23707~m, a 25.07\% improvement; $>$1~m cycles fall from 2.081\% to 0\%.

The semantics are intentionally narrow: these are deliberately corrupted proposal tests, not claims about a specific cyberattack. J demonstrates that the learned stack may propose while an external deterministic layer constrains what reaches the plant.

\subsection{Robust HOCBF final-command filter (K)}
\textbf{Situation K in simple words.} J is a practical projection rule. K replaces it with explicit robust barrier inequalities on a simplified translational model. The goal is stronger mathematical structure, but the guarantee is only conditional on the simplified model, mismatch bound, feasibility, and command-realization assumptions.

K replaces the heuristic predictive envelope with explicit robust high-order CBF inequalities for a translational surrogate.
\begin{equation}
\dot{e}_{p} = e_{v},\qquad \dot{e}_{v} = u - a_{ref} + d,\qquad |d_{j}| \leq 1.6~\mathrm{m/s^{2}}.
\label{eq:surrogate}
\end{equation}

\textbf{Symbols.} $e_{p}$: position-tracking error; $e_{v}$: velocity-tracking error; $u$: commanded acceleration-like input; $a_{ref}$: reference acceleration; $d$: lumped model/disturbance mismatch; $d_{j}$: component $j$ of that mismatch; $1.6$~m/s$^{2}$: assumed componentwise mismatch bound.

The protected set constrains position, velocity, HOCBF auxiliary variables, and command magnitude; the filter projects I's proposal onto the Cartesian product of feasible robust intervals. Under the stated double-integrator surrogate, initial HOCBF-set membership, robust interval feasibility, bounded mismatch, and command-realization assumptions, the applied command satisfies the robust barrier inequalities by construction. This is \textbf{not} a full RotorPy/quadrotor forward-invariance proof.

In the final source-derived campaign, K is completely transparent across all eight healthy scenarios. Under the same post-governor proposal challenges used to stress J, K further reduces RMSE. For the wind3 impulse, I/J/K are approximately 0.3473/0.2614/0.2100~m; for the compound stuck proposal they are 0.3144/0.2398/0.2151~m. K eliminates $>$1~m cycles in both challenges.

\begin{figure}[!htbp]
\centering
\includegraphics[width=\columnwidth,height=0.42\textheight,keepaspectratio]{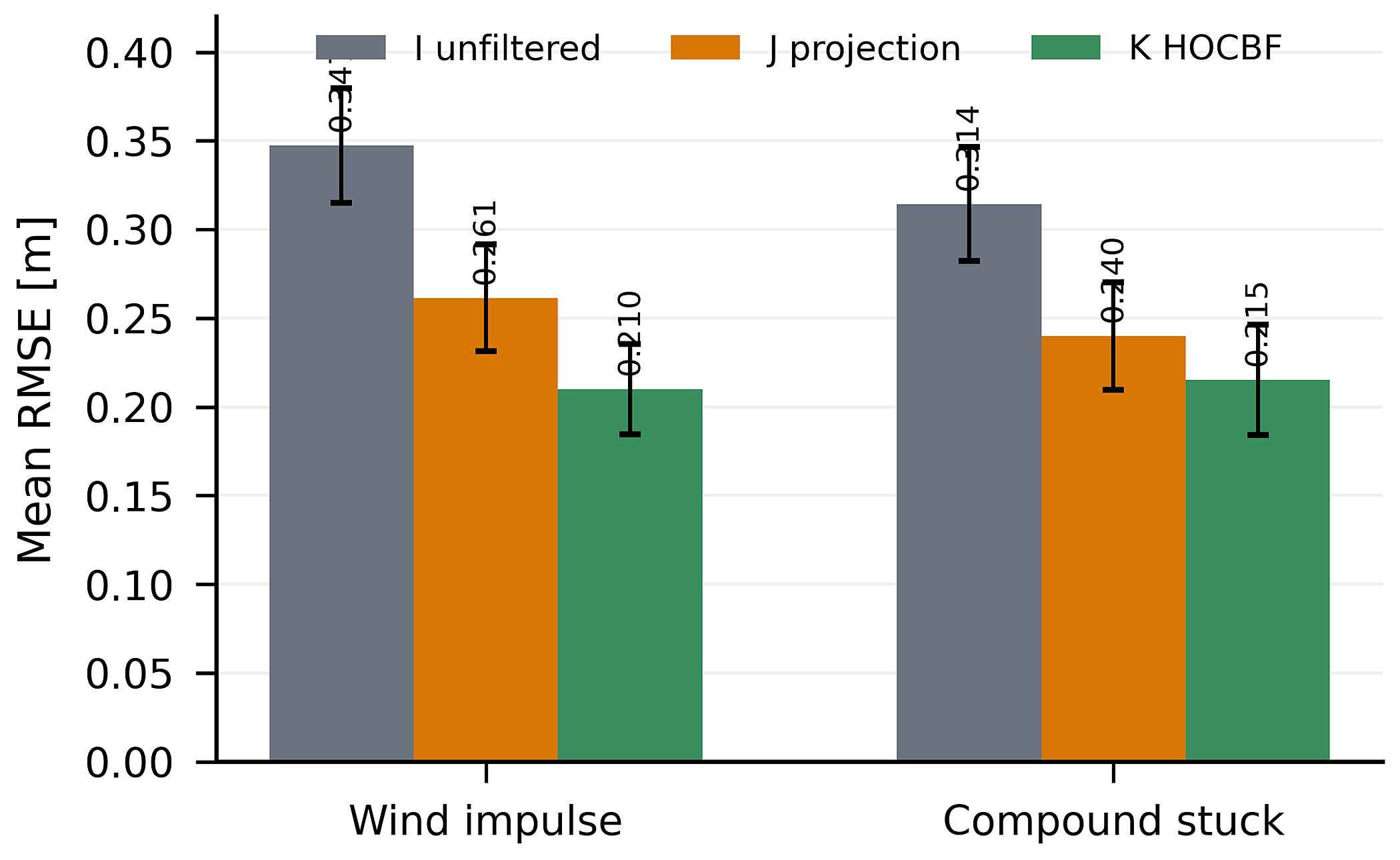}
\caption{Containment of deliberately corrupted post-governor proposals. Mean RMSE is shown for the unfiltered I path, deterministic projection J, and robust HOCBF filter K.}
\label{fig:containment}
\end{figure}

Figure~\ref{fig:containment} shows the role of downstream assurance in containing corrupted control proposals. The corrupted proposal is injected after the learned governor, thereby testing whether the downstream assurance mechanisms can operate independently of the upstream learned component. J limits the resulting deviation through deterministic projection, while K provides additional containment in the tested source-derived cases. These results support the effectiveness of the proposal-containment mechanism under the evaluated conditions, while the mathematical guarantee associated with K remains conditional on the assumptions of its surrogate model and the corresponding model-mismatch bounds.

The strongest safe statement is conditional: \textbf{within the stated surrogate and mismatch assumptions}, K's projected command satisfies explicit robust barrier inequalities. In the fuller source-derived simulator, challenge containment is empirical. During deliberately corrupted proposal windows, actuator lag can transiently make the measured actual acceleration $-$ filtered command exceed the frozen 1.6~m/s$^{2}$ bound, so the formal implication cannot be claimed at every instant of those challenge windows.

\section{RQ6: Does the Assurance Argument Survive a Change in Dynamics?}
\label{sec:rq6}

\subsection{Why transfer is a separate scientific question}
B--K use an AdaptiveQuadBench/RotorPy-inspired source-derived framework, not the full package-native benchmark. L therefore pins upstream AdaptiveQuadBench/RotorPy source components and evaluates the retained controller/filter logic on a more source-faithful multirotor core. The pinned source includes the benchmark vehicle parameters, 6-DOF rigid-body dynamics, aerodynamic drag, motor lag/noise, rotor-efficiency effects, low-level command realization, and Dryden wind generation \cite{b77}. The environment could not execute the full \nolinkurl{run_eval.py}/acados stack because \nolinkurl{acados_template}/\nolinkurl{libacados} and several compiled dependencies were unavailable and outbound network installation was blocked. L is therefore explicitly \textbf{pinned-source core}, not package-native AdaptiveQuadBench/acados.

\subsection{Pinned-source transfer pilot (L)}
\textbf{Situation L in simple words.} A controller and its safety filter may behave differently when moved to more source-faithful dynamics. L therefore asks whether the learned controller and the HOCBF filter transfer together. They do not: the learned path transfers more readily than the original assurance model under Dryden/actuator dynamics.

The small $N=5$/scenario pilot shows that the frozen I path transfers with only modest changes in several non-wind scenarios. K is also transparent in those regimes. Under native-source Dryden wind, however, K becomes active frequently and the original HOCBF envelope is often invalid/infeasible, worsening tracking. This identifies a new failure mode: the learned residual can transfer more readily than the assurance model used to constrain it.

\subsection{Calibration-only HOCBF recalibration and independent rejection (L2)}
\textbf{Situation L2 in simple words.} Maybe K failed only because its disturbance bound was too small. L2 tests that narrow rescue hypothesis using a strict calibration/test split. Larger bounds remove some calibration infeasibility but still fail on untouched Dryden tests, showing that the model structure---not just one threshold---needs revision.

L2 tests the narrow hypothesis that K can be rescued by recalibrating only the constant componentwise mismatch bound and HOCBF state envelope. Calibration and test are strictly separated. Twenty seeds per scenario (10000--10019) are used only for calibration; ordinary final tests use untouched seeds 12000--12009, and post-governor fault challenges use 13000--13009.

Calibration yields
\begin{equation}
d_{\max}^{L2} = [4.492,\ 5.931,\ 6.860]~\mathrm{m/s^{2}},
\label{eq:dmax}
\end{equation}

\textbf{Symbols.} $d_{\max}^{L2}$: vector of calibration-only componentwise mismatch bounds for the L2 transfer study; the three values correspond to the three translational axes and are measured in m/s$^{2}$.

\noindent with enlarged position/velocity bounds using a frozen scale factor of 1.40. Calibration infeasibility is driven to 0\%, but the vertical disturbance component exceeds the fixed 5.5~m/s$^{2}$ command limit, warning that global robust feasibility of the enlarged box is problematic.

Independent Dryden testing confirms the problem. I obtains approximately 0.73337~m mean RMSE while K2 obtains 0.77352~m (+5.48\% degradation). K2 is active on about 28.94\% of cycles, the robust interval is infeasible on about 5.67\%, and the frozen mismatch bound is still exceeded on about 5.59\% of evaluated cycles. Two fresh post-governor proposal-fault challenges also worsen aggregate RMSE: +2.28\% for the impulse case and +6.61\% for the stuck proposal, despite some local peak clipping.

\begin{figure}[!htbp]
\centering
\includegraphics[width=\columnwidth,height=0.42\textheight,keepaspectratio]{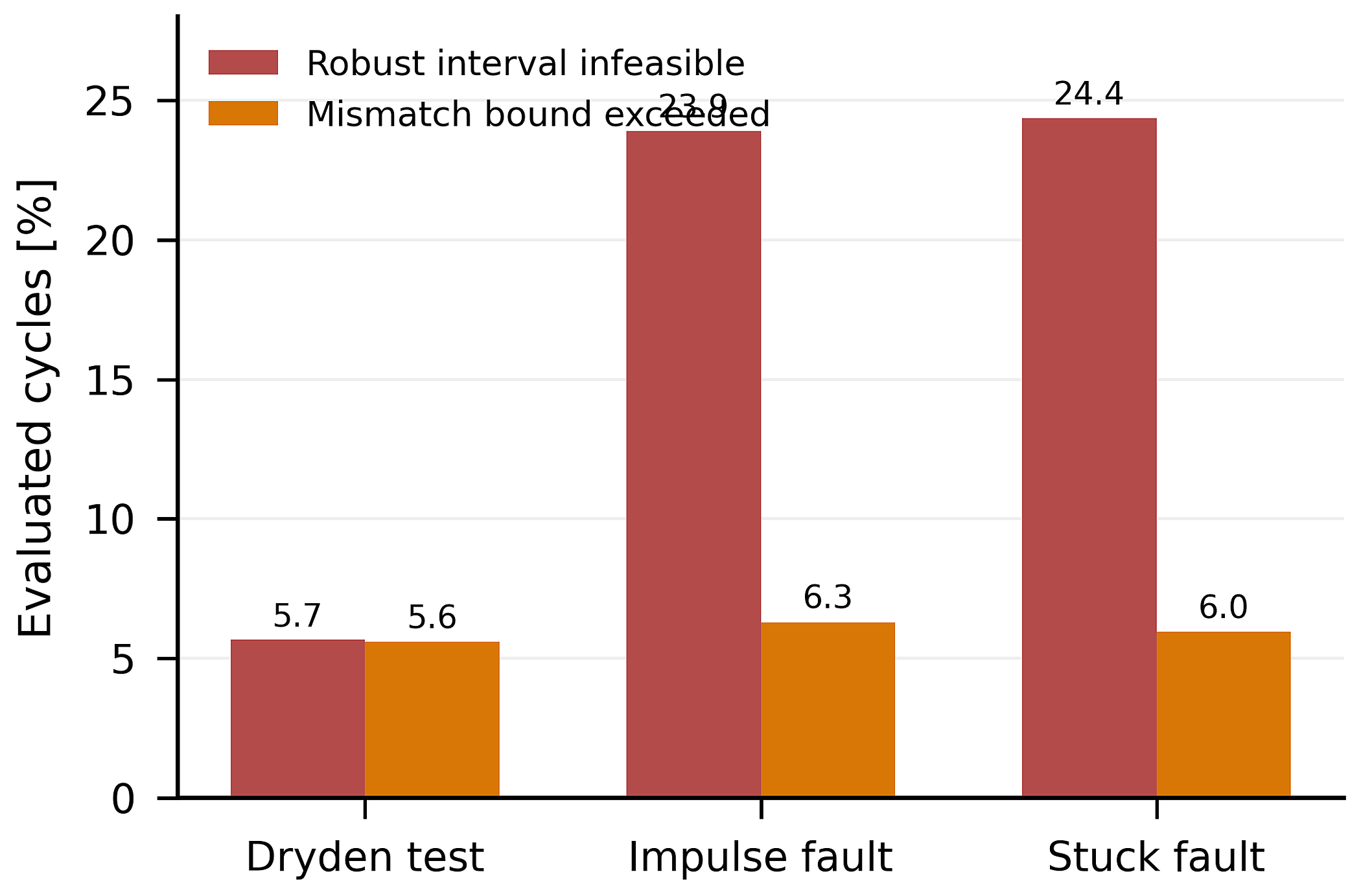}
\caption{Transfer failure after scalar-bound recalibration. The recalibrated K2 filter still exhibits robust-interval infeasibility and mismatch-bound exceedance in Dryden and proposal-fault tests.}
\label{fig:l2}
\end{figure}

Figure~\ref{fig:l2} illustrates the limitations of recalibrating the assurance filter through a single scalar disturbance bound. The recalibrated filter continues to exhibit mismatch-bound exceedances and interval infeasibility, particularly in the more demanding Dryden and actuator cases. These negative results indicate that retuning the disturbance bound alone is insufficient to restore the validity of the assurance model when the underlying dynamics domain changes. The results therefore motivate a reformulation of the safety model itself rather than further adjustment of a single scalar uncertainty parameter.

L2 therefore rejects the simple statement ``the old bound was too small.'' The more defensible interpretation is that the lumped mismatch mixes environmental forcing with command-realization/actuator dynamics in a state-dependent, heavy-tailed way. A scalar constant bound becomes simultaneously too loose for meaningful control design and still too small in the independent tails. This motivates an actuator-aware barrier model such as
\begin{equation}
\dot{e}_{p} = e_{v},\quad \dot{e}_{v} = a_{act} - a_{ref} + d_{ext},\quad \tau_{a}\dot{a}_{act} = a_{cmd} - a_{act},
\label{eq:aa1}
\end{equation}

\textbf{Symbols.} $e_{p}$: position error; $e_{v}$: velocity error; $a_{act}$: realized actuator acceleration; $a_{ref}$: reference acceleration; $d_{ext}$: remaining external/model disturbance; $\tau_{a}$: actuator time constant; $a_{cmd}$: commanded acceleration.

\noindent where command realization is modeled explicitly and the residual robust term is reserved for environmental/model uncertainty.

\section{E1: Actuator-Aware Runtime Safety After Transfer Failure}
\label{sec:e1}

\subsection{Why E1 was necessary}
L/L2 produced an important negative result: the original robust HOCBF treated the difference between commanded and realized acceleration as part of one constant mismatch bound. Under more source-faithful Dryden wind and actuator dynamics, that mismatch became state-dependent and heavy-tailed. Simply enlarging the bound reduced some calibration infeasibility but still failed on untouched tests. The correct next question was therefore structural: \textbf{does the safety model improve when command realization is represented explicitly?}

This idea is not claimed as the first actuator-aware barrier concept. Huang and Chen already show, in a different vehicle/HIL setting, why high-level safety assumptions can fail when low-level actuator dynamics are ignored \cite{b85}. E1 contributes the failure-to-repair sequence inside this paper's assurance chain.

\subsection{Revised actuator-aware model and frozen protocol}
To address the transfer failure identified above, the assurance model is reformulated to represent command realization explicitly. The revised formulation separates actuator dynamics from the remaining external and model uncertainty, providing the basis for the frozen E1 protocol. The resulting translational error model is therefore (\ref{eq:aa1}), in which $\tau_{a}$ is the command-realization time constant.

Three paths are compared: \textbf{P}, the unfiltered bounded proposal; \textbf{LM}, a lumped instantaneous-command robust filter; and \textbf{AA}, the actuator-aware filter. Calibration uses seeds 10000--10019 only. Ordinary final tests use untouched seeds 12000--12099. Fresh post-proposal fault challenges use 13000--13099. The predictive horizon is 0.30~s. The experiment transcribes Hummingbird mass/drag and Dryden recursion from the pinned RotorPy source, but it is an \textbf{independent source-informed implementation}, not package-native AdaptiveQuadBench/acados.

\textbf{Metric definitions.} RMSE measures average tracking error. Envelope-violation duty is the percentage of simulated cycles outside the protected state envelope. Active duty is how often the filter changes or constrains the proposal. Infeasible duty is how often the robust admissible interval is empty. A severe ``stuck proposal'' means the post-governor command is deliberately held at a bad value long enough to stress the downstream safety layer; it is a mechanism test, not a claim about a specific cyberattack.

\subsection{Results}
As reported in Table~\ref{tab:e1}, the severe stuck-proposal evaluation highlights the benefit of explicitly modeling actuator realization within the assurance chain. The actuator-aware (AA) filter reduces both tracking error and envelope-violation duty relative to the unfiltered proposal (P) and the lumped instantaneous-command filter (LM) in the two critical scenarios. The improvement is consistent across the Severe Dryden and Compound cases, while the associated feasibility and intervention behavior remains explicitly reported. These results provide mechanism-level evidence that separating command realization from external disturbance can improve downstream safety containment without implying package-native, hardware-in-the-loop (HIL), or flight validation.

\begin{table}[!htbp]
\caption{E1 severe stuck-proposal results.}
\label{tab:e1}
\centering
\small
\begin{tabularx}{\columnwidth}{@{}p{48pt}p{20pt}p{36pt}X@{}}
\toprule
\textbf{Scenario} & \textbf{Path} & \textbf{RMSE [m]} & \textbf{Safety duty: viol. / infeas. / \textgreater 1~m} \\
\midrule
Severe Dryden & P & 1.4331 & 10.81\% / 0.00\% / 12.15\% \\
Severe Dryden & LM & 0.5264 & 2.18\% / 3.55\% / 7.10\% \\
Severe Dryden & AA & 0.5002 & 1.17\% / 3.02\% / 6.80\% \\
Compound & P & 1.2258 & 10.24\% / 0.00\% / 11.27\% \\
Compound & LM & 0.7867 & 5.87\% / 6.92\% / 9.00\% \\
Compound & AA & 0.7376 & 5.26\% / 6.58\% / 8.64\% \\
\bottomrule
\end{tabularx}
\end{table}

\begin{figure}[!htbp]
\centering
\includegraphics[width=\columnwidth,height=0.42\textheight,keepaspectratio]{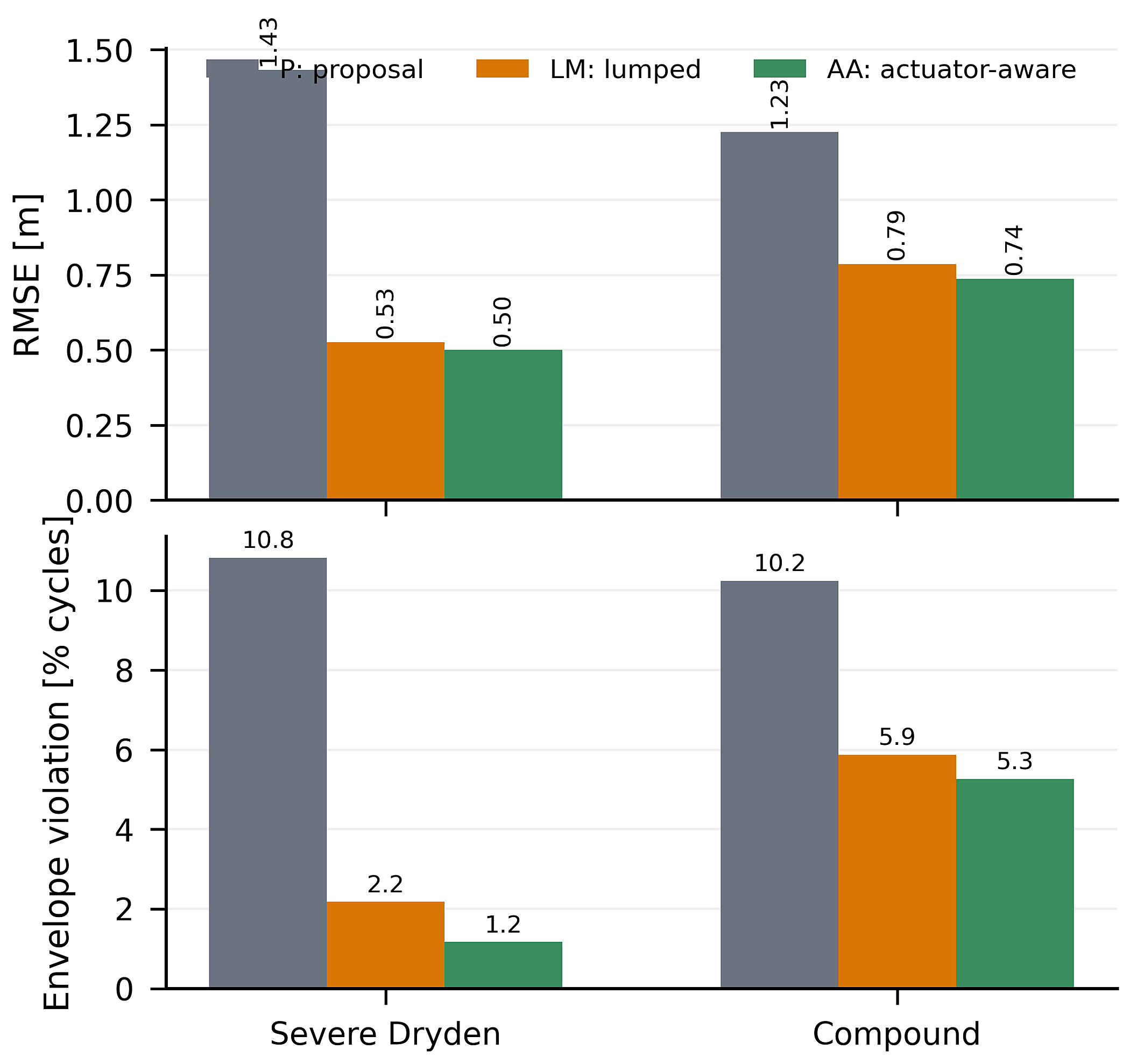}
\caption{Severe stuck-proposal containment. The actuator-aware (AA) filter reduces tracking error and envelope-violation duty relative to the lumped instantaneous-command (LM) filter and the unfiltered proposal (P).}
\label{fig:e1}
\end{figure}

Figure~\ref{fig:e1} illustrates the performance of the actuator-aware (AA) filter under severe stuck-proposal conditions. The AA configuration improves upon the unfiltered proposal and provides a consistent, although modest, improvement over the lumped-command (LM) filter. In the severe Dryden case, AA reduces RMSE by approximately 5.0\% relative to LM and decreases envelope-violation duty by approximately 46.2\%. In the compound case, the corresponding reductions are approximately 6.2\% for RMSE and 10.3\% for envelope-violation duty. These results support the benefit of explicit actuator-aware command realization for the tested severe stuck-proposal scenarios.

Across all six ordinary scenarios, AA is transparent at reported precision: RMSE matches the unfiltered proposal and intervention/infeasibility are 0\%. The short 0.30-s impulse challenge also remains admissible, so non-intervention is correct. The severe 0.80-s stuck challenge is the decisive stress test. Paired AA-versus-LM RMSE differences are significant after Holm correction in both critical scenarios, but the practical effect and provenance boundary matter more than the tiny p-values.

\subsection{E1 conclusion and claim boundary}
E1 supports the structural diagnosis made after L2: \textbf{separating command realization from external disturbance improves the downstream safety filter and reduces some of the conservatism/infeasibility of the lumped model.} It does not establish a package-native acados result, formal full-plant forward invariance, HIL safety, or flight safety. The strongest next confirmation is to run the frozen AA filter around the manuscript's actual retained CeNN/governor wrapper in the full native benchmark.

\section{E2: Cross-Layer Risk-Bounded Energy Admission and In-Flight Adaptation}
\label{sec:e2}

\subsection{Question and protocol}
E2 moves H1/R1 from architecture-only language to direct evidence. The manuscript's preflight contract is given by (\ref{eq:erisk}) and (\ref{eq:admission}).

The experiment asks two simple questions: \textbf{Does the uncertainty margin stop the planner from accepting missions that are likely to violate the protected reserve? If some residual risk remains after takeoff, can measured-energy feedback trigger a safe diversion before the reserve is lost?}

The independent physics-grounded simulation uses 12,000 model-fit missions, 12,000 separate risk-calibration missions, and 48,000 untouched final missions (eight scenarios $\times$ 6,000). The scenarios are nominal, heavy payload, headwind, aged battery, cold temperature, vertical motion, long route, and compound stress. Four policies are compared:
\begin{itemize}
\item \textbf{GEO:} calibrated distance-only admission;
\item \textbf{DET:} deterministic mean-energy twin;
\item \textbf{RISK:} the same mean twin plus a separately calibrated one-sided uncertainty margin;
\item \textbf{ADAPT:} the same RISK preflight gate plus online measured-energy correction and contingency diversion.
\end{itemize}

\textbf{Metric definitions.} Unsafe admission means that a mission is accepted even though the simulated ground truth is infeasible. False rejection means that a truly feasible mission is rejected. Reserve violation among admitted missions means that an accepted mission crosses the protected energy reserve. Coverage is the fraction of true mission energies that fall below the calibrated one-sided upper bound. Diversion is the online safety response used by ADAPT when measured energy indicates that the original mission should no longer continue unchanged.

The frozen target is 97.5\% one-sided upper-bound coverage, with calibration multiplier $\kappa = 2.689$. This is not an electrochemical battery model, package-native AdaptiveQuadBench energy validation, HIL, or flight evidence.

\subsection{Pooled independent-test results}
As reported in Table~\ref{tab:e2}, the pooled results show a clear reduction in energy-related safety risk when uncertainty is explicitly incorporated into mission admission. 

\begin{table*}[!tp]
\caption{E2 pooled final results on 48,000 untouched missions.}
\label{tab:e2}
\centering
\small
\begin{tabularx}{\textwidth}{@{}Xp{0.10\textwidth}p{0.10\textwidth}p{0.10\textwidth}p{0.16\textwidth}@{}}
\toprule
\textbf{Metric} & \textbf{GEO} & \textbf{DET} & \textbf{RISK} & \textbf{ADAPT} \\
\midrule
Admission rate & 75.77\% & 77.73\% & 66.99\% & 66.99\% \\
Unsafe admission among truly infeasible missions & 14.25\% & 7.51\% & 0.344\% & 0.344\% preflight \\
Reserve violations among admitted missions & 4.10\% & 2.11\% & 0.112\% & 0.000\% \\
False rejection of truly feasible missions & 7.08\% & 2.69\% & 14.43\% & 14.43\% \\
Delivery success over all candidate missions & 75.77\% & 77.73\% & 66.99\% & 66.14\% \\
Diversion among admitted missions & 0\% & 0\% & 0\% & 1.34\% \\
\bottomrule
\end{tabularx}
\end{table*}

\begin{figure}[!htbp]
\centering
\includegraphics[width=\columnwidth,height=0.42\textheight,keepaspectratio]{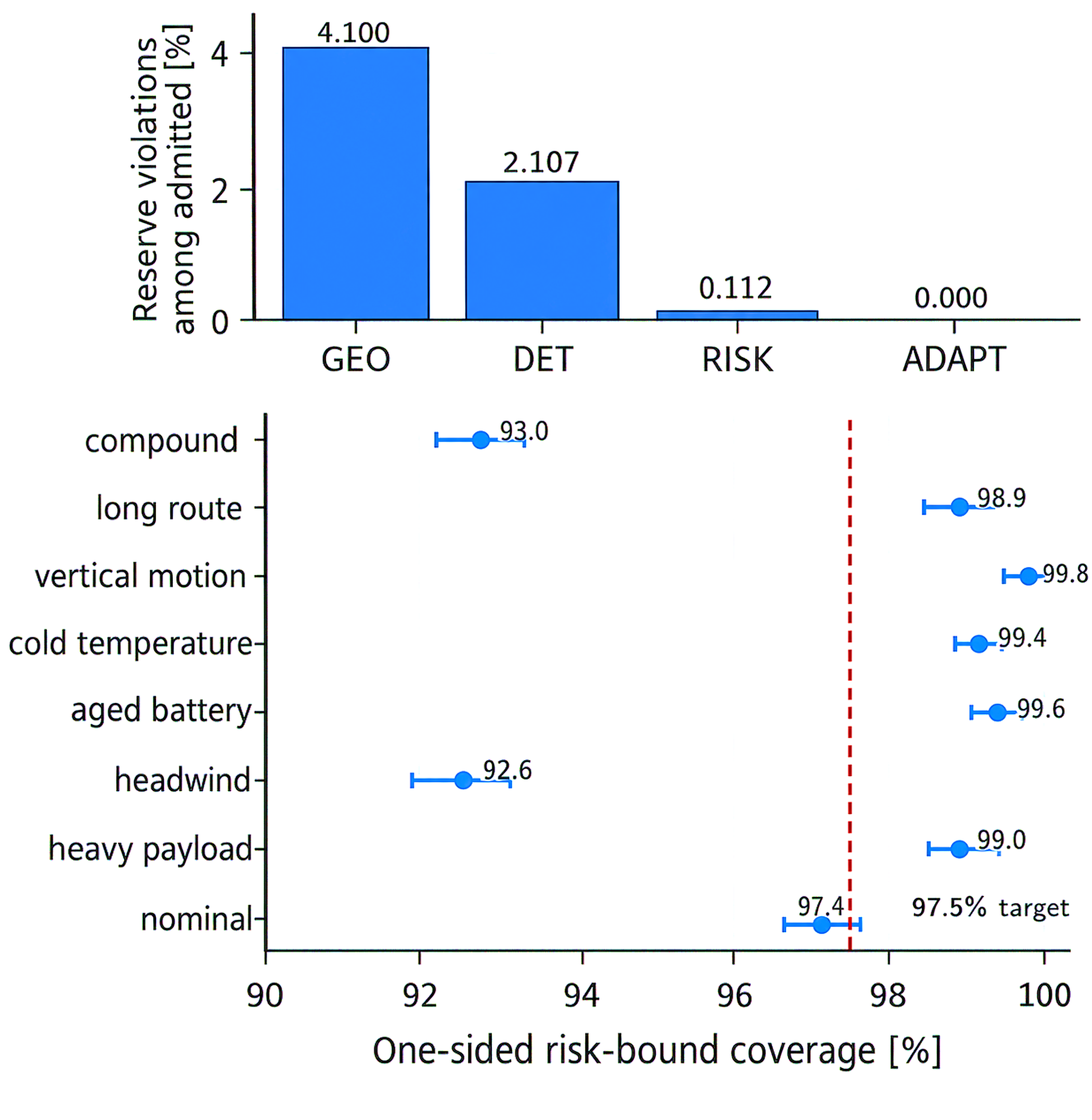}
\caption{E2 energy-risk evidence. Top: pooled reserve violations among admitted missions. Bottom: scenario-wise one-sided risk-bound coverage with 95\% confidence intervals; the dashed line is the 97.5\% calibration target.}
\label{fig:e2}
\end{figure}

The pooled calibrated upper bound covers \textbf{97.46\%} of untouched true mission energies. RISK reduces reserve violations among admitted missions from \textbf{2.11\% to 0.112\%}, a \textbf{94.7\% relative reduction}. ADAPT eliminates the remaining reserve violations in this test set while diverting only \textbf{1.34\%} of admitted missions and lowering overall delivery success by \textbf{0.85 percentage points} relative to RISK. All six preregistered pooled acceptance criteria pass. As illustrated in Figure~\ref{fig:e2}, the pooled reduction in reserve violations is accompanied by substantial variation in risk-bound coverage across operating regimes.

\subsection{The important negative result: pooled calibration is not conditional calibration}
As reported in Table~\ref{tab:e2cov}, the pooled 97.46\% coverage hides substantial regime-dependent variation. Coverage falls to 92.62\% under headwind and 92.97\% under compound stress, while false rejection rises sharply to 46.77\% for long routes and 94.92\% under compound stress. Thus, the pooled calibration is effective overall but not uniformly calibrated across operating regimes, motivating regime- or feature-conditional calibration.

\begin{table}[!htbp]
\caption{E2 risk-bound coverage by scenario.}
\label{tab:e2cov}
\centering
\small
\begin{tabularx}{\columnwidth}{@{}Xp{46pt}p{48pt}p{54pt}@{}}
\toprule
\textbf{Scenario} & \textbf{Coverage} & \textbf{False reject} & \textbf{Reserve viol.} \\
\midrule
nominal & 97.43\% & 0.48\% & 0.00\% \\
heavy payload & 99.03\% & 10.06\% & 0.10\% \\
headwind & 92.62\% & 16.39\% & 0.62\% \\
aged battery & 99.58\% & 19.50\% & 0.02\% \\
cold temperature & 99.35\% & 12.03\% & 0.00\% \\
vertical motion & 99.78\% & 7.74\% & 0.00\% \\
long route & 98.92\% & 46.77\% & 0.11\% \\
compound & 92.97\% & 94.92\% & 0.00\% \\
\bottomrule
\end{tabularx}
\end{table}

The pooled number looks excellent, but it hides two difficult regimes. Under strong headwind and the compound condition, the global uncertainty rule covers only about 93\% of true energies. In long/compound missions the risk gate also becomes very conservative. This means a single global $\kappa$ is useful but not enough for a mature deployment.

The next energy-twin step should therefore use regime- or feature-conditional calibration, conformal methods, or conditional quantiles and should be tested on fresh distributions. Comparing DET and RISK only on missions both policies admit is intentionally not the main statistic because, once admitted, both execute the same physical mission; the gain comes from the admission decision.

\subsection{E2 conclusion and H1 status}
H1 is upgraded from \textbf{Open} to \textbf{Partially supported}. The tested risk margin substantially reduces unsafe admission and protected-reserve violations, and online adaptation can contain the residual risk in the tested set. The claim remains conditional because calibration degrades under strong distribution shift and conservatism can become operationally expensive.

\section{E3: Equal-Budget Classical vs QUBO/Quantum-Inspired Fleet Optimization}
\label{sec:e3}

\subsection{Why E3 matters}
The earlier architecture used QUBO/QI prominently but had no equal-budget experiment. That is not enough. QUBO is a representation, and recent drone-delivery work already compares annealing/QUBO approaches with classical tools \cite{b87}. E3 therefore freezes a harder rule: the QI backend must show a measurable time-to-quality or quality-at-deadline advantage \textbf{after} preprocessing, encoding, solve, decode/repair, and validation are all charged to the same operational deadline.

\subsection{Benchmark design}
The benchmark uses energy- and time-window-feasible route bundles and solves the same set-packing problem with three backends:
\begin{itemize}
\item \textbf{MILP-HiGHS:} strong classical mixed-integer baseline;
\item \textbf{GRASP-LS:} strong anytime greedy randomized adaptive search with local search;
\item \textbf{SB-QI:} CPU discrete Simulated Bifurcation applied to the QUBO formulation.
\end{itemize}

\textbf{Metric definitions.} Optimality gap is the percentage objective loss relative to the offline optimum/reference; smaller is better and 0\% is optimal. Raw feasibility is the fraction of backend outputs that already satisfy the encoded mission constraints before repair. Repaired feasibility is reported separately so deterministic repair cannot hide backend quality. End-to-end time includes the solver plus the preprocessing, decoding/repair, and validation charged by the frozen benchmark protocol.

The fixed end-to-end deadlines are 0.10~s (small), 0.25~s (medium), and 0.50~s (large). The final campaign contains \textbf{144 untouched instances} spanning time-window tightness and protected-reserve levels. A separate long-budget MILP run supplies the offline optimum or a $\leq 10^{-4}$ MIP-gap reference for every final instance. QUBO repair is deterministic and charged to the deadline; raw solver feasibility is also reported so repair does not hide backend failure.

\subsection{Results: H2 is not supported}

\begin{table}[!htbp]
\caption{E3 equal-deadline mean optimality gap and raw feasibility.}
\label{tab:e3}
\centering
\small
\begin{tabularx}{\columnwidth}{@{}p{32pt}Xp{44pt}p{38pt}@{}}
\toprule
\textbf{Scale} & \textbf{Gap [\%]: MILP / GRASP / SB-QI} & \textbf{SB raw feasible} & \textbf{Deadline} \\
\midrule
Small & 0.000\% / 0.149\% / 1.052\% & 2.1\% & 0.10~s \\
Medium & 0.000\% / 0.177\% / 2.614\% & 22.9\% & 0.25~s \\
Large & 0.000\% / 0.817\% / 4.365\% & 25.0\% & 0.50~s \\
\bottomrule
\end{tabularx}
\end{table}

As reported in Table~\ref{tab:e3}, the equal-deadline comparison shows that MILP remains optimal, whereas GRASP and especially SB-QI exhibit increasing objective gaps as problem size grows. SB-QI also has substantially lower raw feasibility within the common deadline, with performance degrading on larger instances. 

\begin{figure}[!htbp]
\centering
\includegraphics[width=\columnwidth,height=0.42\textheight,keepaspectratio]{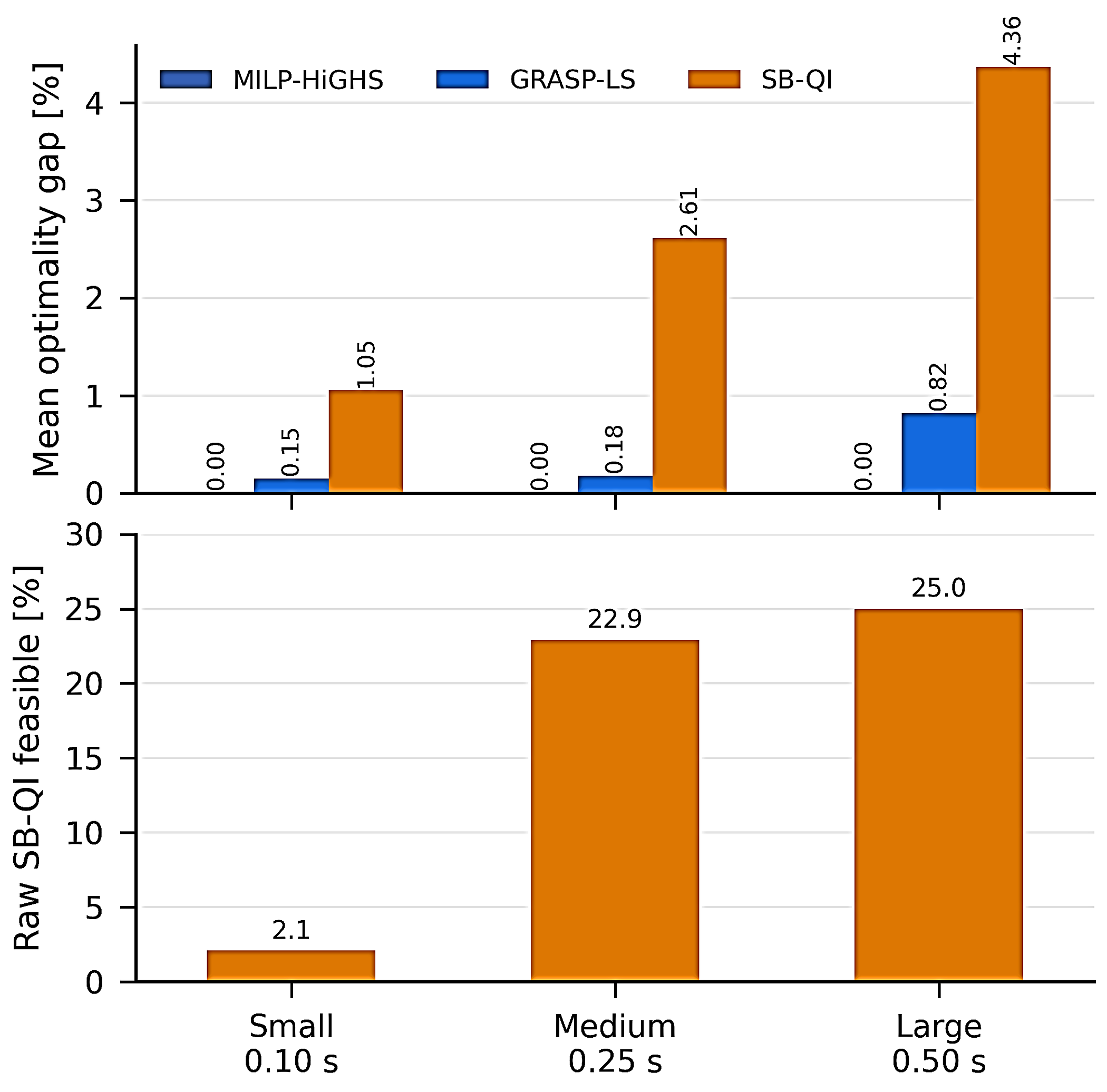}
\caption{E3 equal-budget solver evidence. Top: mean optimality gap by instance scale. Bottom: raw SB-QI feasibility before deterministic repair; repair is charged to the common deadline.}
\label{fig:e3}
\end{figure}

As illustrated in Figure~\ref{fig:e3}, the equal-budget comparison shows that the SB-QI backend exhibits larger optimality gaps and limited raw feasibility compared with the classical baselines.

For medium problems, the paired difference GRASP-LS minus SB-QI is \textbf{\textminus 2.436 percentage points}, with bootstrap 95\% CI approximately \textbf{[\textminus 3.079, \textminus 1.837]}. For large problems the difference is \textbf{\textminus 3.548 percentage points}, CI \textbf{[\textminus 4.260, \textminus 2.872]}. Holm-corrected tests remain significant. These signs are in the wrong direction for H2: SB-QI is worse, not better.

\subsection{Architectural consequence and claim boundary}
The frozen H2 decision is \textbf{NOT SUPPORTED}. QUBO remains useful as a solver-neutral interface, but the architecture should use an anytime solver portfolio and let measured performance determine which backend gets authority. The evidence is CPU Simulated Bifurcation on synthetic-but-physics-grounded fleet instances, not quantum hardware, a quantum annealer, or a dedicated Ising machine. A future hardware study may change the result, but the current manuscript must not imply quantum advantage.

\section{Coordinated Evidence Synthesis and Hypothesis Status}
\label{sec:synthesis}

\subsection{What the complete experiment program changes}
The paper began with components of unequal evidence maturity. The combined program supports one disciplined rule: algorithm labels do not determine authority; measured evidence does. E1--E3 and the historical control/assurance chain are therefore synthesized at the claim level rather than presented as one integrated flight experiment.

The historical residual-control chain already showed that more features, more history, and more nonlinearity do not automatically help. The new experiments extend that lesson across layers:
\begin{itemize}
\item \textbf{E1:} the old assurance model fails to transfer; a structural actuator-aware reformulation improves severe fault containment.
\item \textbf{E2:} a calibrated energy-risk margin sharply reduces reserve violations, but conditional calibration and conservatism remain real costs.
\item \textbf{E3:} the tested QI solver loses to strong classical methods under equal accounting, so QI loses privileged architectural status.
\end{itemize}

This leads to one unifying scientific principle: \textbf{a component earns authority through evidence, and losing evidence is allowed to reduce, remove, or reformulate that authority.}

\subsection{Status of the four original hypotheses}
\textbf{Status in one line.} H1 (energy-risk admission) is partially supported; H2 (solver-regime advantage) is not supported for the tested SB-QI backend; H3 (bounded CeNN residual) is partially supported; and H4 (compositional assurance) is strengthened but remains partial. Appendix~\ref{app:D}, Table~\ref{tab:D2} gives the evidence boundary for each hypothesis.

\subsection{Why the negative results are part of the contribution}
Negative results are part of the contribution because they remove unjustified authority. The constrained-MPC result prevents a universal CeNN claim; D2 removes a history/capacity confound; QNL rejects extra nonlinear complexity; L2 exposes assurance-model transfer failure; E2 separates pooled coverage from conditional calibration; and E3 separates a QI label from demonstrated solver advantage. Together these outcomes make ARA smaller, more falsifiable, and more defensible. Appendix~\ref{app:B} preserves the decisive metrics and Appendix~\ref{app:D} preserves the corresponding wording boundaries.

\subsection{Final strategic-to-actuator authority chain}
The preceding evidence can be summarized as a single authority flow from strategic decision-making to actuator execution. This flow clarifies that prediction and learning generate proposals, whereas validation and assurance determine whether those proposals remain admissible. The final command is therefore reached only after resource, bounded-authority, and safety checks have been applied. The resulting authority chain is summarized as follows:
\begin{equation}
\begin{aligned}
&\text{predict} \rightarrow \text{propose} \rightarrow \text{validate}\\
&\quad \rightarrow \text{bound} \rightarrow \text{assure} \rightarrow \text{execute}
\end{aligned}
\label{eq:chain}
\end{equation}

\textbf{Plain-language message}. Global algorithms may propose a mission. Local learning may propose a correction. Neither gets the final word. Resource validation and safety assurance can say “no,” and the evidence program can also say “this module no longer deserves special status”.

A compact summary is: \textbf{predict; propose; validate; bound; veto if necessary; independently constrain; then execute.}

\section{Threats to Validity and Claim Boundary}
\label{sec:threats}
\textbf{Internal validity.} All results are obtained in simulation. Paired common-random-number seeds, calibration and test splits frozen before the final runs, preregistered acceptance criteria, and Holm correction limit selection and multiplicity effects. However, the simulators, controllers, and analysis scripts were developed by the same team; to mitigate this risk, all reported values were verified against the archived trial-level outputs, which are publicly available.

\textbf{Construct validity.} Tracking RMSE, envelope-violation duty, reserve violations, bound coverage, and optimality gap are proxies for mission safety and efficiency. They do not measure certification-relevant quantities such as worst-case separation or failure probability per flight hour. The E2 energy model relies on a synthetic battery and mission environment rather than an electrochemical model, and E3 charges computation time on a single CPU configuration.

\textbf{External validity.} Experiments B–L2 and E1 are based on a single vehicle class (Hummingbird parameters from the pinned RotorPy source); E2 and E3 use synthetic but physics-grounded missions and fleet instances. No package-native, hardware-in-the-loop, multi-drone, or flight evidence is available, and E1–E3 are coordinated rather than integrated. The results may therefore not transfer to other airframes, battery chemistries, wind fields, or fleet sizes; L/L2 show that such transfer can indeed fail.

\textbf{Conclusion validity.} Several effects are small (e.g., F, G, and QNL). We therefore report effect sizes and confidence intervals rather than relying on p-values alone, and negative outcomes are retained. The simulation-generation runner of the SCG campaign was not recovered, so that campaign can only be re-analysed from its archived trials.

\textbf{Claim boundary.} SCG is benchmark-derived; B--K are source-derived; L/L2 are pinned-source-core; E1 is source-informed mechanism simulation; and E2/E3 are physics-grounded simulations. They are coordinated tests of different ARA contracts, not one package-native/HIL/flight demonstration. Accordingly, E1 supports improved tested filter containment, E2 supports reserve-risk reduction with conditional-calibration/conservatism limits, and E3 supports only the rejection of advantage for the tested CPU SB-QI backend. No certification, universal CBF guarantee, universal 97.5\% conditional coverage, quantum-hardware conclusion, embedded-power claim, or deployment validation is implied. Appendix~\ref{app:D} gives the full claim-to-evidence guardrails.

\section{Reproducibility, Implementation Blueprint, and Evidence Release}
\label{sec:repro}

\subsection{Reproducible prototype and companion evidence}
A reproducible ARA prototype needs seven clean interfaces: energy-aware scenario generation; a strong classical planner with QUBO/QI optional; route/resource validation; a PX4/ROS-compatible nominal controller; a disable-able bounded residual; independent runtime/final-command assurance; and versioned telemetry. The companion archive adds current figures, experiment/claim registries, frozen protocols, available scripts, calibration/trial data, statistics, checksums, smoke tests, and reproduction utilities without fabricating missing historical assets. Appendix~\ref{app:E} gives the reviewer/GitHub workflow and Appendix~\ref{app:G} gives the remaining KPI and deployment gates.

\section{Practical Research Roadmap After This Paper}
\label{sec:roadmap}
Priority next work is integrated confirmation: package-native ARA integration, conditional energy calibration on independent/real data, embedded/HIL timing and power, synchronized mission tests, impaired-network multi-drone validation, and flight evaluation after the assurance model is frozen. QI should be revisited only when a new hardware/encoding/scaling hypothesis provides a falsifiable reason to expect advantage. Appendix~\ref{app:G} specifies the measurable gates.

\section{Conclusion}
\label{sec:conclusion}
Autonomous drone delivery is not one routing problem and not one flight-control problem. It is a two-timescale autonomy problem in which fleet assignment, energy physics, local control, uncertainty, communication, coordination, computational resources, and safety interact. ARA addresses that interaction by separating proposal generation from execution authority: advanced modules may improve performance, but explicit contracts, fallback logic, runtime assurance, and independent final-command checks determine what may actually execute. In this paper, that architectural separation is the precise meaning of ``assured.''

The historical experiments already narrow the learned-control claim. A small CeNN residual can help in favorable matched conditions, but it does not generally outperform strong model-based control. Capacity-matched and representation ablations show that more depth, naive history, derivative features, or structured quadratic CeNN terms are not reliable universal improvements. Selective history, RTA, and independent downstream projection remain useful primarily because they make learned authority bounded and removable. L/L2 then expose a deeper lesson: even when a learned controller transfers reasonably, the \textbf{assurance model itself can fail to transfer} when actuator and disturbance dynamics change.

E1--E3 extend the evidence beyond the local controller, but they remain coordinated rather than integrated experiments. E1 follows the transfer failure with a structural actuator-aware model and shows better severe stuck-proposal containment than the lumped instantaneous-command filter while remaining transparent in healthy cases. E2 shows that risk-bounded energy admission can reduce admitted-mission reserve violations from 2.11\% to 0.112\%, and that online adaptation removes the remaining violations in the tested set, while also exposing poor conditional coverage and conservatism in difficult regimes. E3 gives the tested QI backend an equal-budget comparison and rejects the solver-advantage hypothesis: strong classical methods produce better quality at the same deadlines.

These outcomes make the final novelty claim both narrower and stronger. The paper does \textbf{not} claim the first energy-risk model, first residual learner, first RTA/CBF, first actuator-aware barrier idea, first QUBO drone optimizer, or first planner-controller UAV architecture. Recent work already covers those ingredients \cite{b44,b79,b80,b81,b82,b83,b84,b85,b86,b87,b88,b89}. The contribution is the \textbf{evidence-governed composition}: strategic and local performance modules are replaceable proposal generators; hard resource/safety contracts retain independent authority; and negative evidence is allowed to demote, remove, or structurally reformulate a component.

Package-native end-to-end, embedded/HIL power/timing, multi-drone impaired-network, and flight evidence remain the main confirmation steps before the architecture can be described as deployment-validated.

\sloppy
\appendix

\renewcommand{\thetable}{\Alph{section}.\arabic{table}}
\renewcommand{\thefigure}{\Alph{section}.\arabic{figure}}
\renewcommand{\theequation}{\Alph{section}.\arabic{equation}}
\renewcommand{\appendixname}{Appendix}

\section*{Appendices}
\addcontentsline{toc}{section}{Appendices}

\section{Detailed Experimental Registry}
\setcounter{table}{0}
\label{app:A}
\textbf{Purpose.} Compact trace map from experiment ID to evidence level and the claim each experiment supports.

As summarized in Table~\ref{tab:A1}, the experimental registry provides a compact traceability map linking each experiment to its corresponding evidence and supported claim. 

\begin{table*}[!tp]
\caption{Detailed experimental registry for reproducibility and claim tracing.}
\label{tab:A1}
\centering
\small
\begin{tabularx}{\textwidth}{@{}p{0.05\textwidth}Xp{0.38\textwidth}@{}}
\toprule
\textbf{Trace} & \textbf{Experiment / evidence} & \textbf{Quintessence} \\
\midrule
A & Residual CeNN Feasibility and Dropout -- Synthetic; $N=120$; paired 28~s missions @50~Hz & Feasibility only; generator/training family aligned. \\
SCG & Strong-Baseline Public-Benchmark Check -- SCG-derived; $N=100$; constrained MPC subset $N=20$ & Not package-native; strong constrained MPC wins hard compound condition. \\
B & Derivative-Augmented CeNN Representation -- Source-derived 6-DOF @100~Hz & Derivative planes improve offline fit but not closed loop. \\
C & Autoencoded Derivative CeNN -- Source-derived; $N=100$ & Helps several disturbances, not latency/rotor faults. \\
D & Temporal-History Representation Ablations -- Source-derived; $N=40$ & History looked promising but was capacity-confounded. \\
D2 & Capacity-vs-History Confirmatory Test -- Source-derived; $N=200$ & Capacity-matched current-only wins; history not primary cause. \\
E & Selective-Lag / Representational Interference -- Source-derived; $N=100$ & Coherent history contains information but direct concatenation degrades representation. \\
F & Dual-Branch Bounded History Residual -- Source-derived; $N=100$ & Small robust gain; graceful side outage and exact fallback. \\
G & Event-Gated History Authority -- Source-derived; $N=100$ & Strong nominal/stress authority separation; attribution test fails. \\
H & Binary RTA Fault Containment -- Source-derived; $N=100$ main plus FP/FN/fault campaigns & Preserves tracking, suppresses nominal authority, rejects injected faults. \\
I & Continuous Risk-Aware Authority Governor -- Source-derived; $N=100$ main plus challenges & Near-noninferior to H; strong selectivity; two soft targets fail. \\
J & Predictive Admissibility Projection -- Source-derived; $N=100$ main/challenge & Transparent healthy; empirical proposal-fault containment. \\
K & Robust HOCBF Final-Command Filter -- Source-derived; $N=100$ main/challenge & Transparent healthy; conditional robust-barrier property and stronger containment. \\
L & Pinned RotorPy Transfer Pilot -- Pinned-source core; $N=5$/scenario & I transfers non-wind; K degrades under native-source Dryden. \\
L2 & Native-Dynamics HOCBF Recalibration / Transfer Failure -- Pinned-source core; 20 calibration + 10 independent test/scenario & Scalar-bound recalibration rejected. \\
QNL & Structured Quadratic CeNN Nonlinearity Ablation -- Source-derived; five train replicas; $N=200$ final/scenario & XX/XY extension fails preregistered replacement criterion. \\
E1 & Actuator-Aware Runtime Safety After Transfer Failure -- Independent source-informed; 20 calibration + 100 final/fault seeds & AA improves severe stuck-fault containment over P and LM; healthy transparency preserved. \\
E2 & Risk-Bounded Energy Admission + In-Flight Adaptation -- Physics-grounded; 12,000 model-fit + 12,000 calibration + 48,000 untouched final missions & H1 partially supported; pooled reserve protection strong; conditional calibration/conservatism limitation explicit. \\
E3 & Equal-Budget Solver-Regime Benchmark -- Physics-grounded synthetic fleet; 144 untouched instances $\times$ 3 solvers & H2 not supported; SB-QI worse than strong classical baselines at equal deadline. \\
\bottomrule
\end{tabularx}
\end{table*}

\section{Selected Assurance and Negative-Result Metrics}
\setcounter{table}{0}
\label{app:B}
\textbf{Purpose.} Preserve the decisive positive, null, and negative results, including failed hypotheses and weak effects.

\textbf{Archive pointer.} \nolinkurl{CLAIM_EVIDENCE_MATRIX.csv} and \nolinkurl{docs/EXPERIMENTS_COMPENDIUM.*} trace these results to archived evidence. Full code, data, protocols, and reports are publicly available in the companion repository described in the Data and Code Availability Statement.

\begin{table*}[!tp]
\caption{Decisive assurance, negative-result, and E1--E3 cross-layer metrics.}
\label{tab:B1}
\centering
\small
\begin{tabularx}{\textwidth}{@{}p{0.27\textwidth}p{0.32\textwidth}X@{}}
\toprule
\textbf{Evidence} & \textbf{Decisive result} & \textbf{Meaning} \\
\midrule
SCG: Compound constrained MPC & 0.1762 $\pm$ 0.0595~m, 0\% state-bound violations & Strong model-based baseline beats CeNN in hard compound subset. \\
D2: Capacity-matched current-only vs history & Current-only wins all tested conditions & Rejects simple history-causality interpretation. \\
E: Selective lag concat & $\sim$10.49\% worse stressed mean & Supports representational interference. \\
F: Dual-branch history & +0.115\% stressed mean & Small benefit; architecture useful for fallback more than RMSE. \\
G: Gate selectivity & 37.52$\times$ stressed/nominal & Selective authority; detector-shuffle attribution failed. \\
H: Final nominal RTA authority & 0.0100\% cycles & Rare isolated openings remain. \\
H: Injected faults & deadline 100\%; history 99.975\%; spikes 100\% rejected & Executable contract monitor. \\
I: Authority selectivity & $\sim$5311$\times$ stressed/nominal & Soft 50\% deadline/OOD attenuation targets not both met. \\
J: Proposal-fault RMSE & $\sim$24.9\% and 25.1\% improvement & Empirical deterministic projection. \\
K: Proposal-fault RMSE & $\sim$39.5\% and 31.6\% vs unfiltered I & Conditional HOCBF plus empirical containment. \\
QNL: XX+XY vs linear CeNN & +0.147\% stressed mean; only 2/7 positive-CI stresses & Replacement criterion fails. \\
L2: Native-source Dryden & K2 +5.48\% RMSE vs I; 5.67\% infeasible & Rejects simple scalar-bound transfer. \\
E1: Severe Dryden stuck RMSE & P 1.4331; LM 0.5264; AA 0.5002~m & Explicit command realization improves containment over the lumped filter. \\
E1: Severe Dryden envelope violation & P 10.81\%; LM 2.18\%; AA 1.17\% & AA cuts LM violations by about 46\%. \\
E2: Reserve violation among admitted & DET 2.11\%; RISK 0.112\%; ADAPT 0\% & Risk gate/adaptation materially protect reserve. \\
E2: Conditional coverage & headwind 92.62\%; compound 92.97\% & Global calibration is not uniformly valid. \\
E3: Large-instance gap & MILP 0\%; GRASP 0.817\%; SB-QI 4.365\% & Tested QI solver does not earn preferential status. \\
E3: Raw SB-QI feasibility & 2.1\% / 22.9\% / 25.0\% small/medium/large & Repair is necessary and must be counted. \\
\bottomrule
\end{tabularx}
\end{table*}

As summarized in Table~\ref{tab:B1}, the selected metrics consolidate the decisive positive, null, and negative findings that shape the evidence boundary of the proposed architecture. 

\section{Requirement-Wise Evidence Maturity After the Experimental Program}
\setcounter{table}{0}
\label{app:C}
\textbf{Purpose.} Separate architecture coverage from evidence maturity and identify the next gate required for a stronger claim.

\begin{table*}[!tp]
\caption{Evidence maturity after E1--E3.}
\label{tab:C1}
\centering
\small
\begin{tabularx}{\textwidth}{@{}p{0.05\textwidth}p{0.38\textwidth}X@{}}
\toprule
\textbf{Req.} & \textbf{Evidence after this paper} & \textbf{Remaining gate} \\
\midrule
R1 & Direct E2, partial support & Conditional calibration on independent/real battery-flight data; charging/swapping integration. \\
R2 & Direct E3, with H2 rejection & Larger operational instances / optional dedicated hardware; no QI privilege without new evidence. \\
R3 & Moderate source-derived + SCG strong baseline & Package-native control confirmation and embedded timing. \\
R4 & E2 online diversion + architecture & Integrated route repair/reassignment under dynamic events. \\
R5 & Architecture/review & Multi-drone impaired-network separation experiments. \\
R6 & Partial software timing & Embedded CPU/GPU/RAM/power/thermal/worst-case scheduling. \\
R7 & Strongest local evidence, still conditional & Native full-plant/HIL/flight assurance validation. \\
R8 & Strong reproducibility/traceability; E1--E3 actual data/scripts included & Clean-room external reproduction and deployment validation. \\
\bottomrule
\end{tabularx}
\end{table*}

As summarized in Table~\ref{tab:C1}, the evidence maturity assessment distinguishes the level of support established by E1--E3 from the validation steps that remain necessary for stronger claims. 

\section{Claim-to-Evidence Boundary}
\setcounter{table}{0}
\label{app:D}
\textbf{Purpose.} Define the claim boundary: what the current evidence supports and what wording remains unjustified.

As indicated in Table~\ref{tab:D1}, the claim-to-evidence boundary specifies the wording supported by the available experimental evidence and distinguishes it from claims that remain unjustified. The table provides a consistent reference for interpreting the architectural, energy, solver, residual-control, safety, and reproducibility results, thereby ensuring that the conclusions remain aligned with the demonstrated evidence level and its associated limitations.

\begin{table*}[!tp]
\caption{Claim-to-evidence boundary used throughout the manuscript.}
\label{tab:D1}
\centering
\small
\begin{tabularx}{\textwidth}{@{}p{0.11\textwidth}Xp{0.34\textwidth}@{}}
\toprule
\textbf{Topic} & \textbf{Allowed wording} & \textbf{Wording to avoid} \\
\midrule
Architecture & Evidence-governed Assured Residual Autonomy (ARA); historical AP-QI-CeNN label retained for traceability & First cross-layer UAV architecture \\
Energy E2 & Risk-bounded admission sharply reduced reserve violations in the tested simulation; H1 partially supported & Universal 97.5\% battery-safety guarantee; first energy-risk planner \\
Solver E3 & Tested CPU SB-QI backend did not beat strong classical baselines under equal accounting & Quantum/QI advantage; all quantum methods are inferior \\
Residual CeNN & Useful bounded adaptive complement in some regimes & Universal replacement for LQR/MPC/robust control \\
E1 safety & Actuator-aware model improved mechanism-level containment after L2 failure & First actuator-aware barrier method; formal full-plant proof \\
HOCBF K/L2 & Conditional barrier property in surrogate; transfer failure under changed dynamics & Native RotorPy invariance guarantee \\
Reproducibility & E1--E3 include actual protocols/data/statistics/scripts; historical early campaigns retain documented archive gaps & Every historical simulation is rerunnable from the ZIP \\
\bottomrule
\end{tabularx}
\end{table*}

In Table~\ref{tab:D2}, The results provide qualified support for H1 and H3, reject H2 for the tested SB-QI backend, and strengthen H4 while leaving it conditional. 

\begin{table*}[!tp]
\caption{Status and evidence boundary of the four original hypotheses.}
\label{tab:D2}
\centering
\small
\begin{tabularx}{\textwidth}{@{}p{0.17\textwidth}p{0.20\textwidth}X@{}}
\toprule
\textbf{Hypothesis} & \textbf{Updated status} & \textbf{Evidence boundary} \\
\midrule
H1 energy-risk admission & Partially supported & E2 gives strong pooled reserve-protection evidence, but headwind/compound conditional calibration and long/compound conservatism remain open. \\
H2 solver-regime benefit & Not supported for the tested SB-QI backend & E3 equal-budget CPU benchmark shows SB-QI worse than GRASP-LS and MILP-HiGHS; no claim about quantum hardware. \\
H3 bounded CeNN residual & Partially supported & Strong synthetic feasibility and some source-derived utility; hard benchmark shows no generic superiority over LQR/MPC. \\
H4 compositional assurance & Strengthened but still partial & H/I/J/K support independent authority/containment; L/L2 expose transfer failure; E1 supports actuator-aware reformulation; no full-plant/HIL/flight proof. \\
\bottomrule
\end{tabularx}
\end{table*}

\textbf{Interpretation.} H1 and H3 receive qualified support, H2 is rejected for the tested backend, and H4 is strengthened but still conditional. This table is deliberately placed next to the claim-boundary table because hypothesis status and permissible wording must remain consistent.

\textbf{Rule.} State exactly what was tested, at which evidence level, and what failed; simulation evidence is not certification.

\section{Reproducibility Capsules and Companion GitHub Release}
\label{app:E}
\textbf{Purpose.} The annexes summarize the scientific traceability without duplicating the full archive. The companion reproducibility package is publicly available on GitHub (see the Data and Code Availability Statement) and can also be supplied to the journal as supplementary material.
\textbf{Historical control experiments (A-SCG-B-D2-E-F-G).} The archive traces feasibility, strong baselines, representation/history ablations, protected temporal branches, and event-gated authority. Quintessence: added neural representation is not automatically better; learned authority should remain bounded and removable.

\textbf{Assurance and transfer experiments (H-I-J-K-L-L2-QNL).} The archive covers binary/graded RTA, deterministic projection, conditional HOCBF, transfer/recalibration, and the quadratic-CeNN ablation. Quintessence: independent assurance can contain bad proposals, but its model has a validity domain and may fail to transfer.

\textbf{E1--E3 cross-layer experiments.} E1 archives the actuator-aware repair/retest; E2 the 48,000-mission risk-admission/calibration campaign; and E3 the equal-budget MILP/GRASP/SB-QI benchmark with repair accounting. Together they update H1, H2, and H4 rather than serving as promotional demonstrations.

\textbf{Repository navigation.} The release root contains \nolinkurl{README.md}, \nolinkurl{REVIEWER_START_HERE.md}, \nolinkurl{EXPERIMENT_REGISTRY.csv}, \nolinkurl{CLAIM_EVIDENCE_MATRIX.csv}, \nolinkurl{PROVENANCE.md}, \nolinkurl{CLAIM_BOUNDARY.md}, environment information, checksums, and reproducibility scripts. Experiment-specific code and data remain in stable per-experiment folders so manuscript claims can be traced without renaming historical artifacts.

\textbf{Evidence boundary.} Historical studies remain source-derived/pinned-source; software timing is not HIL timing; E1 is source-informed simulation, E2 is physics-grounded synthetic energy evidence, and E3 evaluates CPU Simulated Bifurcation rather than quantum hardware.

\section{System-Level KPI Maturity and Priority Roadmap}
\setcounter{table}{0}
\label{app:G}
\textbf{Purpose.} This appendix keeps implementation and next-step detail available without diluting the main scientific argument. It separates what is measured now from the evidence needed before stronger deployment claims are justified.

\begin{table}[!htbp]
\caption{System-level KPI families after the expanded experimental program.}
\label{tab:G1}
\centering
\small
\begin{tabularx}{\columnwidth}{@{}p{54pt}X@{}}
\toprule
\textbf{KPI family} & \textbf{Evidence now / remaining gap} \\
\midrule
Routing/solver & E3 direct. Metrics: Objective gap, feasibility, quality-at-deadline, repair cost \\
Energy & E2 direct. Metrics: Prediction/bound coverage, unsafe admission, reserve violations, false rejection, diversion \\
Control & A-SCG-B-QNL direct. Metrics: RMSE, max/p95 error, recovery, control effort \\
Assurance & H-L2 + E1 direct. Metrics: intervention, infeasibility, envelope violations, fallback/fault containment \\
Coordination & Mostly architecture/review. Metrics: minimum separation, conflicts, congestion, link-loss recovery \\
Deployability & Still open. Metrics: RAM/CPU/power, tail latency, thermal, deadline misses, HIL-to-flight consistency \\
\bottomrule
\end{tabularx}
\end{table}

Table~\ref{tab:G1} shows that energy admission, solver selection, control, and local assurance are now supported by direct experimental evidence, whereas coordination and deployability remain comparatively less mature. 

\textbf{Detailed roadmap.} The next experiments should be executed in the following evidence order because each step removes a different uncertainty source.

\textbf{G1. Package-native integrated confirmation.} Re-run a reduced ARA configuration in full Adaptive\-Quad\-Bench/\allowbreak RotorPy/\allowbreak acados using the retained learned wrapper and the frozen E1 actuator-aware final filter. Acceptance requires the manuscript-facing control/assurance conclusions to survive without redefining thresholds after seeing test results.

\textbf{G2. Conditional energy calibration on independent or real data.} Replace the single global risk scale with regime- or feature-conditional conformal/quantile calibration. Evaluate payload, wind direction and magnitude, temperature, battery aging, vertical motion, route length, and compound regimes on independent battery/mission or real-flight data. Report both reserve protection and false-rejection cost.

\textbf{G3. Embedded/HIL timing and electrical power.} Measure p50/p95/p99 and worst-case latency, deadline misses, memory, CPU/GPU load, thermal behavior, and electrical power on the intended flight computer. Software timing on a workstation must not be substituted for these measurements.

\textbf{G4. Synchronized integrated mission experiment.} Run strategic energy admission, route/resource contracts, local nominal/residual control, actuator-aware assurance, measured-energy feedback, diversion, and route repair in one software stack with synchronized logs. This is the experiment that would directly address the present coordinated-versus-integrated evidence gap.

\textbf{G5. Multi-drone impaired-network validation.} Introduce communication delay/loss, stale route versions, deconfliction conflicts, reassignment, charging/swapping, and local collision avoidance. Report minimum separation, contract freshness, recovery time, mission completion, and failure/fallback behavior.

\textbf{G6. Flight validation after model freeze.} Physical flight should follow---not precede---re-establishment of the final assurance model on target dynamics. Freeze models, thresholds, and acceptance criteria before the confirmatory flight campaign, and report any test-triggered model invalidation rather than silently retuning.

\textbf{G7. Optional solver-regime revisit only with a new hypothesis.} Do not keep SB-QI as a default backend after E3. Revisit QI/Ising optimization only if dedicated hardware, a materially different encoding, or a scaling regime supports a preregistered reason to expect better time-to-quality or quality-at-deadline under complete accounting.

\section{Experimental Details of E1--E3}
\setcounter{table}{0}
\label{app:H}

The following appendix consolidates the numerical settings, frozen seed ranges, model parameters, solver configuration, and computing environment required to reproduce E1–E3. These details complement the experiment descriptions in Sections~\ref{sec:e1}--\ref{sec:e3} and make the reported evaluation independently reproducible.

\textbf{E1.} Calibration seeds 10000--10019; untouched test seeds 12000--12099; fresh fault seeds 13000--13099; predictive horizon 0.30~s; impulse challenge 0.30~s; stuck challenge 0.80~s. Identified command-realization time constants $\tau_a = [0.0878,\ 0.0906,\ 0.0638]$~s; lumped mismatch bounds $[1.3996,\ 0.9827,\ 0.6743]$~m/s$^2$; actuator-aware external-disturbance bounds $[1.2349,\ 0.8746,\ 0.6143]$~m/s$^2$.

\textbf{E2.} Base vehicle mass 0.50~kg; four rotors of radius 0.10~m; synthetic 30~Wh battery; hard reserve of 15\% of the SoH-adjusted capacity. Mission energy includes take-off and climb, loaded outbound cruise, delivery hover, unloaded return, landing, and auxiliary load. 12{,}000 model-fit missions (seed 21000), 12{,}000 risk-calibration missions (seed 22000), 48{,}000 final missions (seed block 30000--30007). $\kappa = 2.689$ for 97.5\% one-sided coverage. ADAPT updates the remaining-energy prediction at 25\%, 50\%, and 75\% of mission progress.

\textbf{E3.} 144 untouched instances over three scales, time-window tightness levels, and protected-reserve levels; end-to-end deadlines 0.10/0.25/0.50~s. SB-QI: discrete engine, pressure slope 0.01, 8 agents, time step 0.1, QUBO penalty 1.2. Offline reference: long-budget MILP (optimal or $\leq 10^{-4}$ MIP gap on all instances). H2 decision rule: $\geq 99\%$ repaired feasibility, $\geq 2.0$ percentage-point mean gap advantage on medium or large instances with a paired CI excluding zero after Holm correction, and no deterioration $> 5$ points on the other scale.

\textbf{Computing environment (E3 timings).}
Linux x86\_64, 5 CPU cores, Python 3.13.5, SciPy 1.17.0 (HiGHS), and PyTorch 2.10 (CPU, one thread).

\section*{CRediT authorship contribution statement}
\noindent\textbf{Kyandoghere Kyamakya:} Conceptualization, Methodology, Writing -- original draft, Supervision, Writing -- review \& editing.

\smallskip

\noindent\textbf{Taha Benarbia:} Methodology, Formal analysis, Investigation, Writing -- review \& editing.

\smallskip

\noindent\textbf{Selain K.~Kasereka:} Validation, Formal analysis, Software, Visualization, Writing -- review \& editing.

\section*{Declaration of competing interest}
The authors declare that they have no known competing financial interests or personal relationships that could have appeared to influence the work reported in this paper.

\section*{Funding}
This research did not receive any specific grant from funding agencies in the public, commercial, or not-for-profit sectors.

\section*{Data availability}
The code, experimental protocols, trial-level data, statistical output, and experiment reports supporting the findings of this study are openly available on GitHub at \url{https://github.com/sedjokas/Assured-Residual-Autonomy-for-Drone-Delivery} under the MIT License. No personal or proprietary data were used. Third-party software used or adapted in the experiments (AdaptiveQuadBench, RotorPy, and the HiGHS solver) remains subject to its original licenses.

\section*{Declaration of generative artificial intelligence (AI) and AI-assisted technologies in the writing process} 

The authors acknowledge the use of the generative artificial intelligence tool OpenAI ChatGPT-4o during the preparation of this manuscript. AI assistance was used to improve the readability and language of the manuscript, including grammar, clarity, and text flow. After using this tool, the authors carefully reviewed and edited the content and take full responsibility for the final version of the manuscript.

\section*{Acknowledgements}
The authors acknowledge the Transportation Informatics Group and the Institute of Smart Systems Technologies at the University of Klagenfurt, and the Institute of Maintenance and Industrial Security at the University of Oran 2, for the research environments that motivate this work.

\bibliographystyle{elsarticle-num}
\bibliography{refs}
\end{document}